\documentclass[final,hidelinks,onefignum,onetabnum]{siamart250211}

\usepackage{lipsum}
\usepackage{amsfonts}
\usepackage{graphicx}
\usepackage{epstopdf}
\ifpdf
  \DeclareGraphicsExtensions{.eps,.pdf,.png,.jpg}
\else
  \DeclareGraphicsExtensions{.eps}
\fi

\newsiamremark{remark}{Remark}
\newsiamremark{hypothesis}{Hypothesis}
\crefname{hypothesis}{Hypothesis}{Hypotheses}
\newsiamthm{claim}{Claim}
\newsiamremark{fact}{Fact}
\crefname{fact}{Fact}{Facts}

\title{A Projection-Based Learning Framework for Candidate Vectors in Smoothed Aggregation Algebraic Multigrid\thanks{Submitted to the editors DATE: \today.
\funding{This work is partially supported by the NSFC Major Research Plan - Interpretable and General Purpose Next-generation Artificial Intelligence (Nos. 92570001 and 92370205), NSFC grant 12501604, NSFC grant 12425113, the Basic Research Program of Jiangsu under Grant BK20253039 and Grant BK20250475, and Key Laboratory of the Ministry of Education for Mathematical Foundations and Applications of Digital Technology, University of Science and Technology of China, the Special Program Funding of the Graduate School of the University of Science and Technology of China.}
}}

\author{Xinyi Wang\thanks{School of Mathematical Sciences and Suzhou Institute for Advanced Research, University of Science and Technology of China, China
  (\email{wxy321943220@mail.ustc.edu.cn}).} \and Jingrun Chen\thanks{School of Mathematical Sciences and Suzhou Institute for Advanced Research, University of Science and Technology of China, and Suzhou Big Data \& AI Research and Engineering Center, China (\email{jingrunchen@ustc.edu.cn}).} \and Jiamin Jiang\thanks{School of Artificial Intelligence and Data Science and Suzhou Institute for Advanced Research, University of Science and Technology of China, and Suzhou Big Data \& AI Research and Engineering Center, China
  (\email{jiaminjiang@ustc.edu.cn}). \textbf{Corresponding author.}}
}

\usepackage{amsopn}

\usepackage{booktabs}
\usepackage{graphicx}
\usepackage{placeins}
\usepackage{subcaption}
\usepackage{multirow}
\usepackage{graphicx}

\usepackage{algorithm}
\usepackage{algorithmicx}
\usepackage{algpseudocode}
\usepackage[T1]{fontenc}

\begin{document}

\maketitle
\begin{abstract}
Algebraic multigrid (AMG) is an effective multilevel preconditioner for large-scale sparse linear systems, but its performance depends strongly on the quality of the coarse space. In smoothed aggregation AMG, this space is initialized by candidate vectors representing algebraically smooth, or near-nullspace, error components. Standard candidates, such as the constant vector, may be inadequate for challenging problems, whereas adaptive constructions can suffer from substantial setup costs. We develop a theory-guided, self-supervised learning framework that generates candidate vectors directly from the sparse matrix without requiring labeled solution data. Representing matrices as graphs, a graph neural network (GNN) learns the matrix-to-candidate-space map \(A\mapsto B_\theta\). Motivated by AMG approximation theory and energy minimization, we construct a projection-based objective using the \(A\)-orthogonal projection onto \(\operatorname{Range}(B_\theta)\) together with energy regularization. This candidate space objective avoids constructing the smoothed prolongator or solving coarse problems during training. The learned candidates are supplied to a standard SA-AMG setup, leaving the subsequent hierarchy construction unchanged. Experiments on anisotropic diffusion, linear elasticity, Maxwell-type, synthetic SPD, and mixed-family problems show that the learned candidates reduce GMRES iteration counts and total solution times by up to \(80.9\%\) and \(68.8\%\), respectively. The mixed-family model also transfers effectively across problem classes, suggesting that it captures general algebraic near-nullspace information.
\end{abstract}



\section{Introduction}

Large-scale sparse linear systems \(Ax=b\) arise routinely from discretizations
of partial differential equations, graph-based models, optimization problems,
and scientific simulations. In many applications, the matrix \(A\) is too
large for direct factorization to be efficient in memory or time. Iterative
Krylov subspace methods, such as CG and GMRES, are therefore often preferred,
since their dominant operation is sparse matrix-vector multiplication
\cite{saad2003iterative,barrett1994templates}. Their convergence, however,
depends strongly on the spectral properties of \(A\). Ill-conditioning,
anisotropy, heterogeneous coefficients, and strong variable coupling can all
lead to slow convergence \cite{benzi2002preconditioning}. Preconditioning is
therefore essential. A preconditioner \(M^{-1}\) replaces the original system
by an equivalent, or approximately equivalent, system with more favorable
spectral properties, for example
\begin{equation}\label{eq:intro-preconditioned-system}
    M^{-1}Ax = M^{-1}b .
\end{equation}
Classical preconditioners, such as Jacobi, Gauss--Seidel, incomplete factorizations, sparse approximate inverses, and domain decomposition methods, primarily act at a single algebraic scale. They often reduce local oscillatory errors effectively but may converge slowly on global smooth errors. Multilevel preconditioners address this limitation by combining fine-level relaxation with coarse-space correction. Multigrid methods exploit this complementary mechanism to achieve convergence rates that can be essentially independent of problem size \cite{briggs2000multigrid,mccormick1987multigrid}. Whereas geometric multigrid requires an explicit geometric hierarchy and can
be difficult to apply to irregular problems or unstructured meshes, algebraic
multigrid constructs the hierarchy directly from the sparse matrix \(A\).
This makes it applicable when reliable geometric information is unavailable
\cite{ruge1987algebraic,xu2017algebraic}.

Despite its generality, the performance of AMG can vary substantially with the choice of several coupled setup components, including the strength-of-connection measure, the coarsening or aggregation strategy, and the interpolation operator \cite{ruge1987algebraic,stuben2001review,xu2017algebraic}. These choices
determine whether the hierarchy can represent algebraically smooth error
components while remaining sparse and computationally efficient. In smoothed
aggregation AMG, a central part of this setup is the choice of candidate
vectors. These vectors encode the near-nullspace components, or algebraically
smooth modes, that the tentative interpolation should reproduce
\cite{vanvek1996algebraic}. For scalar diffusion problems, the constant vector
is often a suitable default candidate. For anisotropic, heterogeneous,
vector-valued, indefinite, or purely algebraic problems, however, the dominant
smooth error components may not be well represented by constants alone. In
such cases, the default candidate space can lead to poor interpolation quality
and slow convergence.

When reliable near-nullspace information is not available, adaptive AMG
methods provide a classical way to enrich the candidate space. Adaptive AMG
and adaptive smoothed aggregation apply relaxation or multigrid cycles to
expose error components that are not efficiently reduced. These components are
then used as test vectors or additional candidates in a subsequent AMG setup
\cite{brezina2004adaptive,brezina2005adaptive,brezina2010towards}. Bootstrap
AMG follows a related strategy by using test vectors and least-squares
interpolation to improve the hierarchy
\cite{brandt2011bootstrap,brandt2015bootstrap}. Such adaptive procedures can improve robustness, but this improvement is often accompanied by a substantial increase in setup cost and algorithmic complexity. For some matrix families, the additional adaptive setup may become the dominant part of the computation, and can even exceed the time spent in the subsequent Krylov solve. Moreover, adaptively generated candidates are not uniformly effective across different matrix families. This motivates the development of candidate space construction strategies that
improve coarse-space approximation quality while enabling an efficient AMG
setup.

Machine learning has recently been used to improve iterative linear solvers and preconditioners. Among methods that do not construct an explicit multilevel
hierarchy, three directions are particularly relevant. The first learns a sparse algebraic preconditioner, for example, by correcting a
classical preconditioner, predicting sparse incomplete factors, or learning a
sparse approximate inverse
\cite{trifonov2026learning,li2023learning,li2026learning,hausner2025learning}.
These methods preserve sparse algebraic structure and can be incorporated into
standard Krylov solvers. The second applies a learned model during the
solve phase, for example, to approximate the action of \(A^{-1}\), provide a
nonlinear preconditioning step within a flexible Krylov method, or supply a
learned correction in a hybrid iteration
\cite{rudikov2024neural,hu2025hybrid,chen2025graph}. Directly learning an approximate inverse has been effective for a broad range
of problems, while neural-operator approaches may implicitly reduce
low-frequency errors through the spectral bias of neural networks. Nevertheless, from a multigrid perspective, both directions remain
single-level: they neither explicitly identify algebraically smooth errors nor
construct a coarse space for their correction.

A third direction incorporates machine learning into multigrid or multilevel preconditioners. These studies can be broadly divided into three categories.
First, learning has been used to tune multigrid parameters or improve
individual solver components, including smoothers, local interpolation rules,
and components of multilevel domain-decomposition methods
\cite{huang2022learning,wang2023learning,nastorg2024multi,zou2024}. Related approaches
use operator learning to replace the local eigenvalue problems required to
construct multiscale prolongation operators or Schwarz coarse spaces
\cite{liu2024learning,liu2026graph}. Such improvements can enhance solver
efficiency, but they do not necessarily increase the representational capacity
of the coarse space. Their benefits may therefore be limited when convergence
is primarily constrained by an inadequate representation of algebraically
smooth error components. Second, the prolongation operator \(P\) can be learned directly
\cite{luz2020learning}. Since its sparsity pattern is
determined by classical AMG, the resulting coarse space may remain relatively
large. Consequently, training through the two-grid error-propagation operator
can require costly coarse-grid solves. Third, neural-operator approaches construct coarse or deflation spaces from basis functions extracted from a trained DeepONet, such as the trunk-basis strategy in \cite{kopanivcakova2025deeponet,kopanivcakova2025leveraging}. These methods can effectively capture low-frequency solution components, but they rely on operator learning and are therefore typically trained using labeled input--solution pairs generated by high-fidelity PDE solves. 

The present work learns the candidate vectors used to construct
interpolation in smoothed aggregation AMG. Representing the sparse system
matrix \(A\) as a graph \cite{moore2025graph}, a GNN learns the mapping
\begin{equation}\label{eq:matrix-to-candidate-space-map}
    A \mapsto B_\theta,
\end{equation}
where \(B_\theta\in\mathbb{R}^{n\times k}\) contains \(k\) candidate vectors,
with each row giving their values at one algebraic unknown. The network
is trained without reference solutions, target prolongation operators,
or prescribed candidate vectors. The learning objective combines a sampled residual of the
\(A\)-orthogonal projection onto \(\operatorname{Range}(B_\theta)\)
with energy regularization. The projection term measures how well the
candidate space represents sampled algebraically smooth errors, while
the energy term favors low-energy candidate directions. Defining the
objective on the candidate space avoids repeated construction of the
smoothed prolongator and the associated coarse-grid solves during
training. The predicted candidates are supplied to the finest-level
SA-AMG setup, where local fitting and prolongation smoothing produce
the sparse interpolation operator. Subsequent levels are constructed
by the standard SA-AMG procedure.

The main contributions of this work are summarized as follows.
\begin{itemize}
    \item We introduce a matrix-only GNN framework for generating candidate vectors for
    smoothed aggregation AMG. The method learns an algebraic
    matrix to candidate space map \(A\mapsto B_\theta\), thereby enriching the
    near-nullspace information supplied to SA-AMG while preserving the standard
    AMG hierarchy construction.

    \item We develop a theory-guided candidate vector learning framework grounded in AMG approximation theory. The framework establishes how candidate vectors represent algebraically smooth error components and how this approximation property is inherited by the tentative interpolation and the resulting smoothed prolongator in SA-AMG.

    \item We propose a projection-based training objective defined on the learned
    candidate space. Rather than optimizing directly through the first-level
    smoothed prolongator, this candidate space formulation avoids large
    coarse space projections during training and leads to a more stable and
    computationally practical optimization problem.

    \item We demonstrate the robustness and generalization ability of the
    proposed method on anisotropic diffusion, linear elasticity, Maxwell type,
    synthetic SPD, and mixed benchmark problems. The numerical results show
    that the learned candidate spaces consistently improve upon the default
    constant candidate and adaptive candidate construction. The results demonstrate strong generalization of the learned candidate
generation across mesh resolutions, domain geometries, and coefficient
configurations within the tested PDE families.
\end{itemize}

\section{Algebraic Multigrid and Approximation Properties}
\label{sec:amg-background}

Algebraic multigrid combines relaxation with coarse-space correction to
reduce error components that relaxation alone does not effectively damp.
In smoothed aggregation, sparse interpolation is constructed from local
spaces defined by candidate vectors. Candidate fitting and prolongation
smoothing determine the interpolation, whose quality is assessed through
approximation properties.
\subsection{From relaxation to algebraic multigrid}
\label{sec:relaxation-to-amg}

We consider the SPD system
\begin{equation}\label{eq:spd-linear-system}
    Ax=b,\qquad A\in\mathbb{R}^{n\times n},
\end{equation}
and use the energy norm \(\|v\|_A^2=v^TAv\). Let \(x_*\) be the exact
solution, \(e=x-x_*\) the error, and \(r=b-Ax=-Ae\) the residual. A
stationary iteration updates the current approximation using an
inexpensive approximate solve:
\begin{equation}\label{eq:relaxation-update}
    x^+=x+M^{-1}r,\qquad e^+=Ge,\qquad G=I-M^{-1}A,
\end{equation}
where applying \(M^{-1}\) is inexpensive relative to solving the original
system. The iteration may rapidly damp some error components while
leaving others nearly unchanged. Convergence slows once the latter
components dominate the error.

An error is called algebraically smooth relative to this relaxation
when it is only weakly reduced by \(G\). This definition depends on the
operator and the relaxation, and need not coincide with geometric
smoothness. For example, damped Jacobi uses
\(G=I-\omega D^{-1}A\), with \(D=\operatorname{diag}(A)\). An eigenmode of
\(D^{-1}A\) with eigenvalue \(\lambda\) is multiplied by
\(1-\omega\lambda\), so modes with small \(\omega\lambda\) persist.
Richardson relaxation has the analogous interpretation with \(M^{-1}=\tau I\)
and the eigenmodes of \(A\). Weak damping of these modes limits the
effectiveness of additional relaxation steps.

Coarse-space correction complements relaxation by approximating persistent
error in a subspace \(V_c\) with fewer degrees of freedom.
Let the full-column-rank matrix \(P\in\mathbb{R}^{n\times n_c}\), with
\(n_c<n\), map coarse coordinates to this space, so that
\(V_c=\operatorname{Range}(P)\). We seek a correction \(Pz_c\) and update
\(x\) to \(x+Pz_c\). Requiring the corrected residual to be orthogonal
to \(V_c\) gives
\begin{equation}\label{eq:coarse-correction-equation}
    P^T\bigl(b-A(x+Pz_c)\bigr)=0,
    \qquad (P^TAP)z_c=P^Tr.
\end{equation}
Thus the correction is obtained from a smaller system. This is the
Galerkin coarse-grid problem, with restriction and coarse operator
\begin{equation}\label{eq:spd-galerkin-coarse-operator}
    R=P^T,\qquad A_c=P^TAP.
\end{equation}
Here ``coarse'' refers to the reduced number of unknowns; a geometric
coarse mesh is not required to define the correction.

With an exact coarse solve, the updated error is
\(e^+=(I-\Pi_P)e\), where
\begin{equation}\label{eq:coarse-correction-projector}
    \Pi_P=P(P^TAP)^{-1}P^TA.
\end{equation}
This is the \(A\)-orthogonal projector onto \(V_c\), and hence
\begin{equation}\label{eq:best-energy-approximation-sa-space}
    \|(I-\Pi_P)e\|_A
    =\min_{w_c\in\mathbb{R}^{n_c}}\|e-Pw_c\|_A.
\end{equation}
Coarse correction therefore removes the component represented in \(V_c\).
Its effectiveness depends on how well this space approximates the error
left by relaxation.

Combining relaxation on the original system with a coarse correction
produces a two-grid method. If \(G_1\) and \(G_2\) describe pre-
and post-relaxation, its error propagator is
\begin{equation}\label{eq:two-grid-error-propagation}
    E_{TG}=G_2^{\nu_2}(I-\Pi_P)G_1^{\nu_1}.
\end{equation}
Pre-relaxation damps the components on which it is effective, coarse
correction removes the remaining component represented in \(V_c\), and
post-relaxation acts on the corrected error. Two-grid convergence thus
depends on the ability of the coarse space to approximate components
that are poorly reduced by relaxation.

For a large problem, even \(A_c\) may be too large to solve directly at
each iteration. The same construction can then be applied to this coarse
system, replacing its exact solve by relaxation and a correction on a still
smaller space. Repeating this process until a small system can be solved
directly gives a multigrid hierarchy. Geometric multigrid obtains
these levels from a hierarchy of meshes. Algebraic multigrid instead
constructs the interpolation operators and coarse matrices from the
algebraic problem, without requiring such a mesh hierarchy
\cite{briggs2000multigrid,ruge1987algebraic,xu2017algebraic}. Its setup must
therefore identify suitable coarse spaces from the available matrix and
near-nullspace information. Smoothed aggregation constructs these spaces
by fitting representative smooth vectors on local groups of unknowns.

\subsection{Candidate vectors and smoothed aggregation}
\label{sec:sa-candidates}

The interpolation matrix \(P\) must approximate persistent error while
retaining sparse columns. Smoothed aggregation constructs such an
interpolation by fitting a small collection of representative smooth
vectors on local groups of unknowns, called aggregates. These
candidate vectors are stored as
\begin{equation}\label{eq:learned-candidate-matrix}
    B=[b_1,\ldots,b_k]\in\mathbb{R}^{n\times k}.
\end{equation}
Here \(B\) denotes generic candidates, independently of how they are obtained.
They can be prescribed from physical information or computed adaptively.
For scalar diffusion, a constant is a common local model of smooth error;
for elasticity, rigid-body modes provide physically motivated candidates.
Adaptive smoothed aggregation instead exposes persistent errors by relaxing
homogeneous problems or applying tentative multigrid cycles and uses the
resulting vectors to improve the space
\cite{vanvek1996algebraic,brezina2004adaptive,brezina2005adaptive}.

The global candidates describe the error components to be represented.
To incorporate this information into sparse interpolation, partition the
fine unknowns into \(N_a\) disjoint aggregates \(\mathcal{A}_j\).
Ordering the rows by aggregate gives the block-diagonal embedding
\begin{equation}\label{eq:tentative-interpolation-aggregates}
    T=\operatorname{diag}
    \bigl(B|_{\mathcal{A}_1},\ldots,B|_{\mathcal{A}_{N_a}}\bigr)
    \in\mathbb{R}^{n\times N_a k}.
\end{equation}
If \(I_c=\boldsymbol{1}_{N_a}\otimes I_k\), then
\begin{equation}\label{eq:block-injection-candidate-vectors}
    TI_c=B.
\end{equation}
The columns of \(T\) are aggregate-local copies of the candidates. Their
coefficients can vary independently between aggregates, so
\(\operatorname{Range}(B)\subseteq\operatorname{Range}(T)\), and the tentative
space is generally much larger than the global candidate space.

Local factorizations \(B|_{\mathcal{A}_j}=Q_jR_j\) provide orthonormal
bases for the column spaces of the restricted candidate matrices.
Removing redundant directions while preserving these local spaces yields
\begin{equation}\label{eq:local-candidate-fitting}
    T_Q=\operatorname{diag}(Q_1,\ldots,Q_{N_a}),\qquad
    B_c=\begin{bmatrix}R_1\\ \vdots\\ R_{N_a}\end{bmatrix},\qquad
    T_QB_c=B.
\end{equation}
The effective coarse dimension is
\(n_c=\sum_j\operatorname{rank}(B|_{\mathcal{A}_j})\), equal to \(N_a k\)
when all local candidate matrices have rank \(k\). This idealized
range-preserving description separates the aggregate count from the number
of coarse degrees of freedom.

Candidate fitting ensures local representation, but its columns are
confined to individual aggregates and can change abruptly across their
boundaries. Prolongation smoothing modifies these local basis functions
using the couplings in the matrix. For example, one damped-Jacobi step gives
\begin{equation}\label{eq:sa-prolongator-from-tentative}
    P_{SA}=ST_Q,\qquad S=I-\omega D^{-1}A
\end{equation}
with a suitably chosen damping parameter. Thus
\(P_{SA}B_c=SB\): With the same coarse coefficients \(B_c\), exact reproduction holds if and only if \(SB=B\), and approximately when the candidates are little changed by
\(S\). Low-energy candidates are therefore useful for approximate
reproduction after smoothing, whereas tentative interpolation provides
exact fitting.
Prolongation smoothing and the relaxation used in a solve are separate
components, even when both use Jacobi iterations.

Additional candidates enlarge the local space when their restrictions add
independent directions, but also increase the coarse dimension and may
increase operator complexity. Candidate selection must therefore balance
local approximation quality against the cost of the resulting hierarchy.
The fitting identities guarantee reproduction of the prescribed candidates.
The accuracy of coarse correction, however, also depends on approximation
of errors outside their span. This requires an assessment of the full
interpolation space.

\subsection{Weak and strong approximation properties}
\label{sec:optimal-spaces}

By \eqref{eq:best-energy-approximation-sa-space}, the error after coarse
correction is the best-approximation error from \(\operatorname{Range}(P)\)
in the energy norm. The weak and strong approximation properties bound
approximation errors for all vectors in terms of their energy or residual.
The weak
approximation property (WAP) takes the form
\begin{equation}\label{eq:weak-approximation-property}
    \min_{w_c}\|v-Pw_c\|_2^2
    \leq\frac{K_W}{\|A\|_2}\|v\|_A^2,
    \qquad v\in\mathbb{R}^n.
\end{equation}
For moderate \(K_W\), vectors whose Rayleigh quotient is small relative
to \(\|A\|_2\) must therefore admit a small relative approximation error
in the Euclidean norm. The strong approximation property (SAP) controls
the approximation error in the energy norm:
\begin{equation}\label{eq:strong-approximation-property}
    \min_{w_c}\|v-Pw_c\|_A^2
    \leq\frac{K_S}{\|A\|_2}\|Av\|_2^2,
    \qquad v\in\mathbb{R}^n.
\end{equation}
The right-hand side involves the residual of the homogeneous equation.
SAP therefore requires errors with small residuals to be approximated
accurately in the norm governing coarse correction. Uniform approximation
estimates require \(K_W\) or \(K_S\) to remain bounded as the problem
parameters and discretization vary. Their role in convergence estimates
also depends on compatible assumptions on the relaxation
\cite{falgout2004generalizing,xu2017algebraic}. In SA-AMG, these properties assess the approximation quality of the space \(\operatorname{Range}(P_{SA})\) obtained after candidate fitting and smoothing.

\section{Graph Neural Network Generation of Candidate Vectors}

Prescribed candidates require problem-specific near-nullspace information;
adaptive constructions obtain such information through repeated relaxation
or multigrid cycles. We parameterize candidate generation by a GNN acting
on the sparse matrix graph and supply its output to the standard SA-AMG
construction described in
Section~\ref{sec:sa-candidates}.

\subsection {Matrix-induced graph representation}

We use the sparse matrix graph as the input representation for this learning
task. The nonzero pattern of \(A\) induces a graph on which many relevant
algebraic operations are local, including sparse matrix-vector products,
relaxation, strength-of-connection measures, and interpolation rules. As
discussed in \cite{moore2025graph}, GNNs are well suited to computations on
sparse matrices, since message passing and aggregation naturally accommodate
variable-size graphs and irregular sparsity patterns. Specifically, we
associate the sparse matrix \(A\) with the graph
\begin{equation}\label{eq:matrix-induced-graph}
    \mathcal{G}_A=\mathcal{G}(A)=(\mathcal{V},\mathcal{E}).
\end{equation}
Each vertex \(i\in\mathcal{V}\) represents the \(i\)-th matrix index, or
equivalently the \(i\)-th row/column position of \(A\). The diagonal entry
\(A_{ii}\) is treated as local information attached to node \(i\). The edge
set is determined by the off diagonal sparsity pattern:
\begin{equation}\label{eq:matrix-graph-edge-set}
    (i,j)\in\mathcal{E}
    \quad \Longleftrightarrow \quad
    i\neq j
    \ \text{and}\ 
    A_{ij}\neq 0 .
\end{equation}
Thus, an edge represents a nonzero off-diagonal coupling between two matrix
indices, and the corresponding matrix entry \(A_{ij}\) is used as an edge
attribute.

This construction converts the sparse operator into an input for graph
learning. The vertices carry node features \(v_i\in\mathbb{R}^{d_{\rm node}}\),
including local diagonal information, while the edges carry edge features
\(e_{ij}\in\mathbb{R}^{d_{\rm edge}}\) derived from the corresponding
off diagonal entries of \(A\). In the implementation, the graph is stored in
the standard edge-index format \cite{fey2019fast}:
\begin{equation}\label{eq:edge-index-format}
    \texttt{edge\_index}\in\mathbb{N}^{2\times |\mathcal{E}|},
\end{equation}
together with node and edge attributes. For SPD matrices, the off-diagonal
sparsity pattern is symmetric, so the matrix graph may be interpreted as an
undirected graph, although it is represented by directed edges in the
message passing implementation.

The use of \(\mathcal{G}_A\) is motivated by the locality of sparse matrix
operations on this graph. For example,
\begin{equation}\label{eq:graph-local-matrix vector-product}
    (Ax)_i=A_{ii}x_i+\sum_{j:\,j\neq i,\ A_{ij}\neq 0} A_{ij}x_j,
\end{equation}
depends only on node \(i\) and its algebraic neighbors. This locality is
consistent with the aggregation mechanism of graph neural networks: one
message-passing layer collects information from immediate algebraic
neighbors, whereas multiple layers collect information from multi-hop
neighborhoods. Hence, the GNN can extract local algebraic patterns from the
sparse matrix without forming dense global quantities.

In this work, the graph representation is used to generate candidate vectors
for AMG. The GNN defines a mapping
\begin{equation}\label{eq:gnn-candidate-map}
    G_\theta:
    \left(\mathcal{G}_A,\{v_i\}_{i\in\mathcal{V}},
    \{e_{ij}\}_{(i,j)\in\mathcal{E}}\right)
    \longmapsto
    B_\theta\in\mathbb{R}^{n\times k},
\end{equation}
where \(k\) is the prescribed number of candidate vectors. Unlike GNN-based
sparse approximate inverse methods, in which the network output is associated
with edges and assembled into a sparse matrix, our network output is
associated with nodes. The \(i\)-th row of \(B_\theta\) is generated from the
final embedding of node \(i\) and contains the values of the \(k\) learned
candidate vectors at the corresponding algebraic unknown.

This matrix-induced graph representation is purely algebraic. It does not
require geometric coordinates or mesh connectivity, although such information
can be incorporated as node features when available. Consequently, the same
GNN framework can be applied to sparse matrices arising from different
discretizations and problem sizes. Although \(B_\theta\) is a dense node-wise
candidate matrix, it is constructed through local message passing over the
sparse matrix graph. The sparsity required by AMG is introduced subsequently
when \(B_\theta\) is embedded into the tentative interpolation and the
smoothed prolongator.

\subsection{GNN architecture}

\begin{figure}[htbp]
    \centering
    \includegraphics[width=1\textwidth]{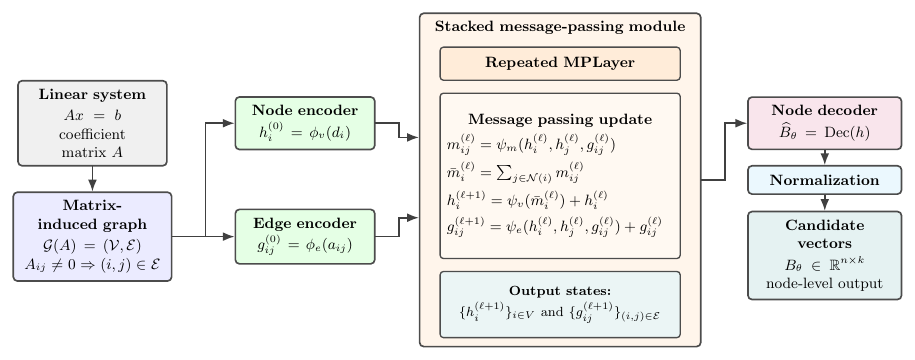}
    \caption{Network architecture for generating candidate vectors from the
    matrix-induced graph. Node and edge attributes are encoded into hidden
    representations, updated by stacked message-passing layers, and decoded
    into the candidate matrix \(B_\theta\).}
    \label{fig:gnn-architecture}
\end{figure}

The candidate matrix \(B_\theta\) is generated by a graph neural network
defined on the attributed matrix graph \(\mathcal{G}(A)\). The network follows
an encoder--processor--decoder architecture \cite{gilmer2017neural, battaglia2018relational}: node and edge encoders map the
raw attributes to hidden representations, a stacked message-passing module
updates these representations, and a decoder maps the final node states to
candidate-vector values. An overview of the architecture is shown in
Figure~\ref{fig:gnn-architecture}.

Let \(d_i\in\mathbb{R}^{d_{\rm node}}\) denote the node attribute of
\(i\in\mathcal{V}\), and let \(a_{ij}\in\mathbb{R}^{d_{\rm edge}}\) denote
the edge attribute associated with \((i,j)\in\mathcal{E}\). The node and edge
encoders are given by
\begin{equation}\label{eq:gnn-node-edge-encoding}
    h_i^{(0)}=\phi_v(d_i),
    \qquad
    g_{ij}^{(0)}=\phi_e(a_{ij}),
\end{equation}
where \(h_i^{(0)},g_{ij}^{(0)}\in\mathbb{R}^{d_h}\), and \(d_h\) is the hidden
feature dimension.

The processor consists of \(L\) message-passing layers. At layer \(\ell\), the
message sent from node \(j\) to node \(i\) is computed from the current target
node state, source node state, and edge state:
\begin{equation}\label{eq:gnn-edge-message}
    m_{ij}^{(\ell)}
    =
    \psi_m\left(h_i^{(\ell)},h_j^{(\ell)},g_{ij}^{(\ell)}\right).
\end{equation}
The incoming messages are aggregated as
\begin{equation}\label{eq:gnn-message-aggregation}
    \bar m_i^{(\ell)}
    =
    \sum_{j\in\mathcal{N}(i)} m_{ij}^{(\ell)} .
\end{equation}
The node and edge states are then updated by residual transformations:
\begin{equation}\label{eq:gnn-node-update}
    h_i^{(\ell+1)}
    =
    \psi_v\left(\bar m_i^{(\ell)}\right)
    +
    h_i^{(\ell)},
\end{equation}
and
\begin{equation}\label{eq:gnn-edge-update}
    g_{ij}^{(\ell+1)}
    =
    \psi_e\left(h_i^{(\ell)},h_j^{(\ell)},g_{ij}^{(\ell)}\right)
    +
    g_{ij}^{(\ell)} .
\end{equation}
Thus, node and edge representations are updated jointly, allowing the network
to refine both local unknown states and algebraic coupling information across
successive message-passing layers.

After the final message-passing layer, a node decoder maps each final node
state \(h_i^{(L)}\) to the corresponding row of the candidate matrix:
\begin{equation}\label{eq:gnn-node-decoder}
    (B_\theta)_{i,:}
    =
    \operatorname{Dec}\left(h_i^{(L)}\right)
    \in\mathbb{R}^{k},
\end{equation}
where \(k\) is the prescribed number of candidate vectors. Hence, the network
output is node-based: each node produces the values of all \(k\) candidate
vectors at the corresponding algebraic unknown.

Let \(Z_\theta\) denote the matrix of decoded node values. A reduced QR
factorization \(Z_\theta=B_\theta R_\theta\) is applied before evaluating
the loss and supplying candidates to SA-AMG. When \(Z_\theta\) has full
column rank, this gives \(B_\theta^TB_\theta=I_k\) and preserves its column
space. The normalization prevents the energy penalty from being reduced
merely by shrinking the candidate amplitudes. Full column rank is also
needed for the inverse in the candidate projector.

\subsection{From learned candidates to SA-AMG setup}

The GNN is used only at the finest level of the AMG setup. Given the original
matrix \(A_0\), we first construct its attributed matrix graph
\(\mathcal{G}(A_0)\). The trained GNN then produces the finest-level candidate
matrix
\begin{equation}\label{eq:gnn-finest-level-candidate}
    B_0 = G_\theta(\mathcal{G}(A_0))\in\mathbb{R}^{n_0\times k},
\end{equation}
where \(k\) is the prescribed number of candidate vectors. The columns of
\(B_0\) are used as candidate vectors in the finest-level smoothed
aggregation setup.

After \(B_0\) is generated, the remaining hierarchy is constructed by the
standard PyAMG smoothed aggregation procedure \cite{bell2022pyamg}. The GNN does not generate
candidate matrices on coarse levels; instead, the subsequent candidates are
produced internally by PyAMG through candidate fitting during the recursive
hierarchy construction. The overall procedure is summarized in
Algorithm~\ref{alg:gnn-sa-amg}.

\begin{algorithm}[htbp]
\caption {GNN-enhanced smoothed aggregation AMG}
\label{alg:gnn-sa-amg}
\begin{algorithmic}[1]
\Require Fine-level matrix \(A_0\), trained GNN \(G_{\theta}\).
\Ensure Multilevel hierarchy \(\mathcal{H}\).

\State Construct the graph representation \(\mathcal{G}(A_0)\) associated with \(A_0\).
\State Generate the finest-level candidate matrix \(B_0 = G_{\theta}(\mathcal{G}(A_0))\).
\State Call the PyAMG smoothed aggregation solver with the GNN-generated candidates:
\[
    \mathcal{H}
    =
    \operatorname{SA}_{\mathrm{PyAMG}}(A_0,B_0).
\]

\Statex
\Statex \textbf{Internal PyAMG hierarchy construction}
\State Initialize the finest level with \((A_0,B_0)\).

\For{\(\ell=0,1,\ldots\) until the PyAMG stopping criterion is satisfied}
    \State Compute the strength of connection matrix \(C_\ell=\mathcal{S}(A_\ell,B_\ell)\).
    \State Construct the aggregation operator \(\operatorname{Agg}_\ell=\mathcal{A}(C_\ell)\).
    \State Fit the candidates to obtain
    \[
        (T_\ell,B_{\ell+1})
        =
        \operatorname{FitCandidates}(\operatorname{Agg}_\ell,B_\ell).
    \]
    \State Smooth the tentative prolongator:
    \[
        P_\ell
        =
        \mathcal{M}_{P}(A_\ell,T_\ell,C_\ell,B_{\ell+1}).
    \]
    \State Define the restriction operator \(R_\ell=P_\ell^{T}\).
    \State Form the Galerkin coarse grid operator \(A_{\ell+1}=R_\ell A_\ell P_\ell\).
    \State Add \((A_{\ell+1},B_{\ell+1},P_\ell,R_\ell)\) to the hierarchy.
\EndFor

\State Attach the default PyAMG pre- and post-smoothers.
\State \Return \(\mathcal{H}\).
\end{algorithmic}
\end{algorithm}

At level \(\ell\), PyAMG first computes a strength of connection matrix
\(C_\ell\) from the current operator \(A_\ell\) and candidate matrix
\(B_\ell\). This matrix identifies strong algebraic couplings and is used to
form aggregates. The aggregation operator \(\operatorname{Agg}_\ell\)
partitions the current unknowns into local aggregates, thereby determining
the sparsity structure of the tentative interpolation.

The candidate matrix \(B_\ell\) is then fitted to these aggregates, producing
a tentative prolongator \(T_\ell\) and a coarse-level candidate matrix
\(B_{\ell+1}\):
\begin{equation}\label{eq:fit-candidates}
    (T_\ell,B_{\ell+1})
    =
    \operatorname{FitCandidates}(\operatorname{Agg}_\ell,B_\ell).
\end{equation}
Thus, although the GNN generates only \(B_0\), the subsequent candidate
matrices \(B_1,B_2,\ldots\) are generated internally by the SA-AMG setup
through candidate fitting.

The tentative prolongator is smoothed to obtain the interpolation operator on
level \(\ell\):
\begin{equation}\label{eq:pyamg-smoothed-prolongator}
    P_\ell
    =
    \mathcal{M}_{P}(A_\ell,T_\ell,C_\ell,B_{\ell+1}),
\end{equation}
where \(\mathcal{M}_{P}\) denotes the prolongation smoothing routine used by
PyAMG. With
\begin{equation}\label{eq:pyamg-restriction-operator}
    R_\ell=P_\ell^T,
\end{equation}
the next coarse operator is formed by the Galerkin product
\begin{equation}\label{eq:pyamg-galerkin-coarse-operator}
    A_{\ell+1}
    =
    R_\ell A_\ell P_\ell .
\end{equation}
This process is repeated until the PyAMG stopping criterion is satisfied, and
the default PyAMG pre- and post-smoothers are then attached to the hierarchy.

This construction clarifies the role of the learned component. The GNN
replaces the default finest-level candidate matrix by \(B_0\), while the
strength measure, aggregation, candidate fitting, prolongation smoothing,
Galerkin coarse grid construction, and relaxation choices remain within the
standard SA-AMG framework. Thus, the learned model modifies the finest-level
information injected into the AMG hierarchy, whereas the multilevel hierarchy
itself is constructed by PyAMG.

\subsection{Computational limitation of the \(P_{SA}\)-based objective}
\label{sec:objective-motivation}
Candidate fitting and prolongation smoothing map the learned candidates
to the first-level prolongator \(P_{SA}\). The error remaining after
the associated coarse correction therefore provides a measure of candidate
quality. The \(A\)-orthogonal projector onto the resulting interpolation
space is
\begin{equation}\label{eq:a-orthogonal-projection-sa-space}
    \Pi_{P_{SA}}=P_{SA}(P_{SA}^TAP_{SA})^{-1}P_{SA}^TA.
\end{equation}
Let \(\mathcal D_s\) be a distribution of errors that persist after
relaxation, obtained, for example, by relaxing random initial errors in
the homogeneous equation. Evaluating the correction on these probes gives
the sampled objective
\begin{equation}\label{eq:approximation-loss-sa}
    \mathcal L_{appr}(P_{SA})
    =\mathbb E_{e\sim\mathcal D_s}
      \bigl[\|(I-\Pi_{P_{SA}})e\|_2^2\bigr].
\end{equation}
This objective measures the expected squared Euclidean norm of the error
left by an \(A\)-orthogonal correction, whose best-approximation property
holds in the energy norm.

However, using this loss directly for training is computationally demanding. Since \(P_{SA}\) is the first level prolongator, its coarse space is
still relatively large. Although the number of coarse variables is smaller than the number of fine variables, the first-level coarse space remains large during training. Evaluating the projection therefore requires either forming and solving with \(P_{SA}^T A P_{SA}\) for every sampled error vector, or differentiating through a full SA-AMG setup involving aggregation, candidate fitting, orthogonalization, and prolongation smoothing. Consequently,
evaluating the projection term requires forming the coarse matrix
\begin{equation}\label{eq:psa-coarse-matrix}
    A_c=P_{SA}^TAP_{SA}.
\end{equation}

There are two ways to compute \(\Pi_{P_{SA}}e\), both of which are
unfavorable for training. One may explicitly form and invert \(A_c\), but this
introduces a large matrix inverse into the computational graph and may lead to
unstable gradients. Alternatively, one may avoid explicit inversion by solving
\begin{equation}\label{eq:psa-projection-linear-system}
    A_c y = P_{SA}^T A e,
\end{equation}
for each sampled error vector \(e\). This avoids forming \(A_c^{-1}\), but it
turns each loss evaluation into a coarse-level linear solve, making training
expensive and potentially less stable.

There is also an implementation difficulty: \(P_{SA}\) is not the direct output
of the GNN. It is obtained only after aggregation, candidate fitting, local
orthogonalization, and prolongation smoothing within the SA-AMG setup.
Differentiating through this full construction would substantially complicate
the training pipeline.

For these reasons, we replace the \(P_{SA}\)-based objective with a trainable
surrogate defined directly on the learned candidate matrix \(B_\theta\).

\subsection{Candidate-space projection}

To avoid differentiating through the full SA-AMG construction, we replace the
projection onto the smoothed prolongation space by a projection onto the
candidate space generated directly by the GNN. Let
\begin{equation}\label{eq:candidate-space-definition}
    V_{B_\theta}=\operatorname{Range}(B_\theta),
\end{equation}
denote the subspace spanned by the learned candidate vectors. Since
\(B_\theta\in\mathbb{R}^{n\times k}\) with \(k\ll n\), this space has much
smaller dimension than the first level SA-AMG coarse space associated with
\(P_{SA}\).

The \(A\)-orthogonal projection onto \(V_{B_\theta}\) is
\begin{equation}\label{eq:candidate-space-a-projection}
    \Pi_{B_\theta}
    =
    B_\theta
    (B_\theta^T A B_\theta)^{-1}
    B_\theta^T A.
\end{equation}
For any error vector \(e\), \(\Pi_{B_\theta}e\) is the best approximation to
\(e\) in \(V_{B_\theta}\) with respect to the \(A\)-inner product; equivalently,
\begin{equation}\label{eq:candidate-space-best-approximation}
    \|e-\Pi_{B_\theta}e\|_A
    =
    \min_{v\in V_{B_\theta}}\|e-v\|_A .
\end{equation}

This projection is considerably cheaper than the corresponding
\(P_{SA}\)-based projection. Instead of inverting or solving with the large
coarse matrix \(P_{SA}^TAP_{SA}\), it only requires the small dense matrix
\begin{equation}\label{eq:candidate-space-gram-matrix}
    B_\theta^T A B_\theta\in\mathbb{R}^{k\times k}.
\end{equation}
Since \(k\) is the number of learned candidate vectors and is chosen to be
small, this operation is inexpensive and stable compared with the first level
coarse solve associated with \(P_{SA}\).

The candidate-space projection also reflects the role of \(B_\theta\) in the
SA-AMG setup. The GNN outputs candidate vectors that are subsequently fitted
to aggregates and used to construct the tentative prolongation. Thus, before
aggregation and smoothing are applied, the most direct assessment of the
learned output is how well \(\operatorname{Range}(B_\theta)\) captures
algebraically smooth error components. In this sense, \(\Pi_{B_\theta}\) provides a trainable surrogate for the
projection induced by \(P_{SA}\). 

\subsection{Candidate-space surrogate loss and connection to SA-AMG prolongation}
\label{sec:candidate-loss-analysis}

Using the candidate-space projection, we replace the \(P_{SA}\)-based objective
by the trainable surrogate
\begin{equation}\label{eq:candidate-space-surrogate-loss}
    \mathcal{L}(B_\theta)
    =
    \mathbb{E}_{e\sim\mathcal{D}_s}
    \left[
        \|(I-\Pi_{B_\theta})e\|_2^2
    \right]
    +
    \alpha\,\operatorname{tr}(B_\theta^T A B_\theta),
\end{equation}
where
\begin{equation}\label{eq:candidate-space-projection}
    \Pi_{B_\theta}
    =
    B_\theta(B_\theta^T A B_\theta)^{-1}B_\theta^T A
\end{equation}
is the \(A\)-orthogonal projection onto \(\operatorname{Range}(B_\theta)\).
The first term measures the Euclidean size of the sampled smooth error
component not captured by the learned candidate space, while the second term
penalizes high-energy candidate directions.

The loss is evaluated after QR normalization, so that
\(B_\theta^TB_\theta=I_k\), with \(\alpha\geq0\). Under this constraint,
the energy term depends only on the candidate subspace, and normalization
prevents it from being reduced merely by rescaling the candidate vectors.
The approximation term admits a direct comparison with the errors in the
WAP and SAP inequalities for any probe distribution.

\paragraph{Relation to approximation properties}
For a full-column-rank candidate matrix \(B\), let
\(V_B=\operatorname{Range}(B)\), \(r_B(e)=(I-\Pi_B)e\), and
\(\mathcal L_{\mathrm{data}}(B)=\mathbb E_{e\sim\mathcal D_s}
\|r_B(e)\|_2^2\). Since \(\Pi_Be\in V_B\) and \(\Pi_B\) is
\(A\)-orthogonal, the approximation errors satisfy
\begin{equation}\label{eq:candidate-wap-sap-errors}
    \begin{aligned}
        \min_y\|e-By\|_2^2
        &\leq\|r_B(e)\|_2^2,\\
        \min_y\|e-By\|_A^2
        &=\|r_B(e)\|_A^2
        \leq\lambda_{\max}(A)\|r_B(e)\|_2^2.
    \end{aligned}
\end{equation}
Taking expectations bounds the mean squared Euclidean best-approximation
error by the data term, and the mean squared energy best-approximation
error by \(\lambda_{\max}(A)\) times that term. These are the errors on
the left-hand sides of \eqref{eq:weak-approximation-property} and
\eqref{eq:strong-approximation-property} with \(P=B\). The corresponding
WAP and SAP constants additionally normalize by \(\|e\|_A^2\) and
\(\|Ae\|_2^2\), respectively, and take a supremum over nonzero vectors.
Equation~\eqref{eq:candidate-wap-sap-errors} therefore controls
approximation errors on the probe distribution without equating the loss
to either worst-case constant. By deriving the eigendecomposition of the probe covariance, we can determine whether the sampled projection loss and the WAP and SAP constants are minimized by the same candidate subspace.

For Richardson relaxation, this comparison follows from the common
eigenbasis of the error propagator and \(A\). Let
\(Aq_i=\lambda_iq_i\), with orthonormal \(q_i\) and
\(0<\lambda_1\leq\cdots\leq\lambda_n\), and fix \(1\leq k<n\).
Set \(G_R=I-\tau A\), where \(0<\tau\leq\lambda_n^{-1}\).
Then \(G_Rq_i=(1-\tau\lambda_i)q_i\), with nonnegative damping factors
that decrease with \(\lambda_i\). Relaxation therefore damps the
low-eigenvalue modes least effectively.

To obtain probes with this spectral weighting, let \(e=G_R^\nu\xi\),
where \(\nu\geq1\) and \(\xi\) has zero mean and covariance \(I\).
The covariance of \(e\) is \(\Sigma=G_R^{2\nu}\), with eigenpairs
\((q_i,(1-\tau\lambda_i)^{2\nu})\). The least-damped modes thus have
the largest variance in the probe distribution. For any
\(k\)-dimensional space \(V\), let \(\Pi_V\) denote its
\(A\)-orthogonal projector. Euclidean best approximation gives
\begin{equation}\label{eq:richardson-sampled-lower-bound}
    \mathbb E\|e-\Pi_Ve\|_2^2
    \geq\mathbb E\min_{v\in V}\|e-v\|_2^2
    \geq\sum_{i=k+1}^n(1-\tau\lambda_i)^{2\nu}.
\end{equation}
For the second inequality, let the columns of \(Q_V\) form a Euclidean
orthonormal basis of \(V\). The expected best-approximation error is
\(\operatorname{tr}(\Sigma)-\operatorname{tr}(Q_V^T\Sigma Q_V)\), whose
minimum is the sum of the \(n-k\) smallest covariance eigenvalues.
Both inequalities attain equality for
\(V_k^*=\operatorname{span}\{q_1,\ldots,q_k\}\), since the Euclidean
and \(A\)-orthogonal projectors coincide on this eigenspace.
The same space minimizes the energy term. Expanding an orthonormal
basis in the eigenbasis of \(A\) yields
\begin{equation}\label{eq:candidate-trace-minimum}
    \min_{B^TB=I_k}\operatorname{tr}(B^TAB)=\sum_{i=1}^k\lambda_i,
\end{equation}
with equality for \(\operatorname{Range}(B)=V_k^*\). The data and energy
terms therefore admit a common minimizer, so an orthonormal basis of
\(V_k^*\) minimizes the composite loss in this setting.

The same spectral ordering determines the optimal candidate-space
approximation constants. Let \(K_W(V)\) and \(K_S(V)\) be the smallest
constants in \eqref{eq:weak-approximation-property} and
\eqref{eq:strong-approximation-property}, respectively, for an
interpolation matrix with range \(V\). Then
\begin{equation}\label{eq:common-optimal-wap-sap-space}
    \begin{aligned}
        \min_{\dim V=k}K_W(V)&=K_W(V_k^*)
            =\frac{\lambda_n}{\lambda_{k+1}},\\
        \min_{\dim V=k}K_S(V)&=K_S(V_k^*)
            =\frac{\lambda_n}{\lambda_{k+1}}.
    \end{aligned}
\end{equation}
To obtain the WAP lower bound, choose a nonzero vector in
\(\operatorname{span}\{q_1,\ldots,q_{k+1}\}\cap V^\perp\).
Its Euclidean best-approximation error is \(\|e\|_2\), while
\(\|e\|_A^2\leq\lambda_{k+1}\|e\|_2^2\). For SAP, choose a nonzero
vector in the same spectral space that is \(A\)-orthogonal to \(V\).
Its energy best-approximation error is \(\|e\|_A\), and
\(\|Ae\|_2^2\leq\lambda_{k+1}\|e\|_A^2\). Both intersections contain
a nonzero vector by dimension counting. For \(V=V_k^*\), expansion in the
eigenbasis gives equality in both bounds. Thus, under the stated
assumptions, the sampled objective and the worst-case approximation
criteria admit a common minimizing space despite their different
weightings of the error.

This common space is also optimal for the corresponding two-grid
iteration. With one Richardson pre-relaxation step, one post-relaxation
step, and an exact coarse solve, the error propagator associated with a
space \(V\) is \(G_R(I-\Pi_V)G_R\). The optimal coarse space minimizes
its energy norm among spaces of prescribed dimension
\cite{xu2017algebraic,brannick2018optimal}. In the present setting,
\begin{equation}\label{eq:richardson-optimal-space}
    V_k^*=\operatorname{span}\{q_1,\ldots,q_k\},\qquad
    \min_{\dim V=k}\|G_R(I-\Pi_V)G_R\|_A
    =(1-\tau\lambda_{k+1})^2.
\end{equation}
For \(V=V_k^*\), coarse correction eliminates the first \(k\) eigenmodes,
and the remaining eigenvalues are \((1-\tau\lambda_i)^2\), \(i>k\).
For an arbitrary \(V\), the similarity transformation by \(A^{1/2}\)
maps the error propagator to
\(G_R^2-G_R\widehat\Pi_VG_R\), where
\(\widehat\Pi_V=A^{1/2}\Pi_VA^{-1/2}\) is an orthogonal projector.
The transformed operator is positive semidefinite, and the subtracted
term is positive semidefinite with rank at most \(k\). Eigenvalue
interlacing therefore gives \((1-\tau\lambda_{k+1})^2\) as a lower bound
for the largest eigenvalue of the transformed error operator, proving
optimality.

The composite loss, the candidate-space WAP and SAP constants, and the
Richardson two-grid convergence factor therefore share a minimizing
\(k\)-dimensional space. Aggregation subsequently embeds the candidates in a sparse
interpolation space of generally larger dimension. Relating the spectral
characterization to this interpolation therefore requires an approximation
estimate for the fitting and smoothing operations.

Before prolongation smoothing, exact local fitting ensures that the
tentative interpolation space \(\operatorname{Range}(T_Q)\) contains
the entire candidate space \(\operatorname{Range}(B)\). After smoothing, approximation also depends on the stability of \(S\)
and its action on the errors being represented. The following estimate
quantifies these two effects without requiring \(S\) to be invertible.

\begin{proposition}[A transfer estimate for candidate-space approximation]
\label{prop:candidate-transfer}
Let \(A\) be SPD, and suppose candidate fitting and local orthogonalization
satisfy
\begin{equation}\label{eq:sa-transfer-assumptions}
    TI_c=B,\qquad
    \operatorname{Range}(T_Q)=\operatorname{Range}(T),\qquad
    P_{SA}=ST_Q.
\end{equation}
Assume that, for some \(C_S\geq0\),
\(\|Sv\|_A\leq C_S\|v\|_A\) for all \(v\), and that the error \(e\)
under consideration satisfies
\begin{equation}\label{eq:smoothing-stability-perturbation}
    \|(I-S)e\|_A\leq\delta\|e\|_A.
\end{equation}
Then
\begin{equation}\label{eq:candidate-transfer-bound}
    \min_w\|e-P_{SA}w\|_A
    \leq C_S\min_y\|e-By\|_A+\delta\|e\|_A.
\end{equation}
\end{proposition}

\begin{proof}
The fitting assumptions imply
\(\operatorname{Range}(B)\subseteq\operatorname{Range}(T_Q)\). For every
\(y\), there is therefore a \(w\) with \(T_Qw=By\). Consequently,
\[
    \min_w\|e-ST_Qw\|_A
    \leq\|e-SBy\|_A
    =\|(I-S)e+S(e-By)\|_A
    \leq\delta\|e\|_A+C_S\|e-By\|_A.
\]
Taking the minimum over \(y\) proves the result.
\end{proof}

Combining the proposition with \eqref{eq:candidate-wap-sap-errors} relates
the candidate residual directly to the smoothed interpolation error:
\begin{equation}\label{eq:sampled-loss-transfer}
    \left(\min_w\|e-P_{SA}w\|_A\right)^2
    \leq2C_S^2\lambda_{\max}(A)\|r_B(e)\|_2^2
       +2\delta^2\|e\|_A^2.
\end{equation}
If the stability and perturbation bounds
hold with common constants \(C_S\) and \(\delta\) for almost every probe,
and \(\mathbb E\|e\|_A^2<\infty\), taking expectations yields
\begin{equation}\label{eq:expected-loss-transfer}
    \begin{aligned}
        &\mathbb E_{e\sim\mathcal D_s}
            \left[\min_w\|e-P_{SA}w\|_A^2\right]\\
        &\qquad\leq2C_S^2\lambda_{\max}(A)\mathcal L_{\mathrm{data}}(B)
            +2\delta^2\mathbb E_{e\sim\mathcal D_s}\|e\|_A^2.
    \end{aligned}
\end{equation}
The data loss controls the first term in the upper bound for the expected
squared energy approximation error of the first smoothed coarse space;
the second term measures the perturbation of the probes by prolongation
smoothing. This estimate complements the spectral characterization:
the latter identifies a common minimizing space under Richardson
assumptions, while \eqref{eq:expected-loss-transfer} relates candidate
approximation to SA interpolation under fitting, stability, and
perturbation assumptions.

\section{Benchmark Problems and Implementation Details}

This section describes the benchmark problems used to evaluate the proposed method. We consider several sparse SPD matrix families generated from PDE
discretizations and algebraic constructions. For the PDE-derived datasets, the
matrices are assembled with Firedrake on two-dimensional random star shaped
domains generated by Gmsh \cite{geuzaine2009gmsh}. The assembled PETSc matrices are converted once to
SciPy CSR format for all subsequent experiments \cite{rathgeber2016firedrake, balay2025petsc, virtanen2020scipy}.

\begin{figure}[htbp]
    \centering
    \includegraphics[width=0.7\textwidth]{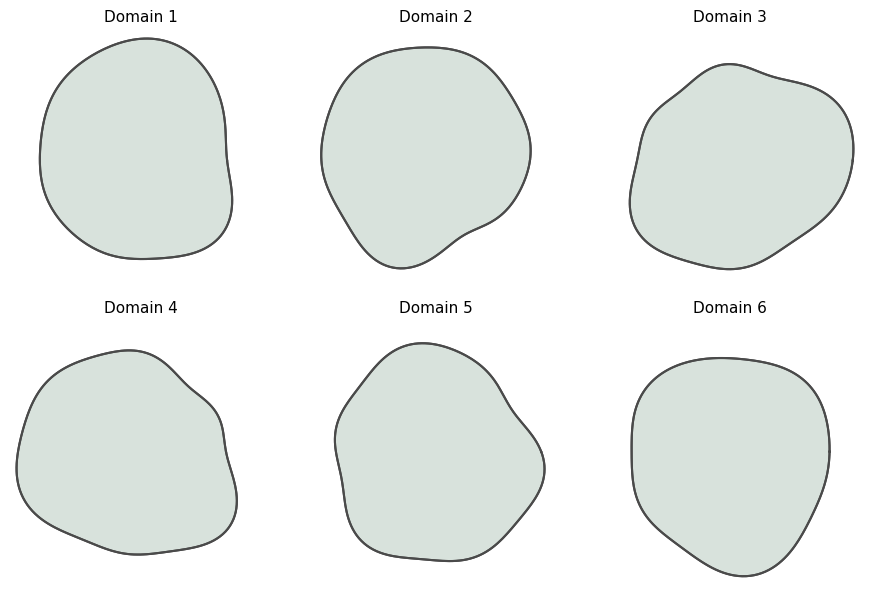}
    \caption{Representative random computational domains used in
    the PDE-derived benchmark problems.}
    \label{fig:benchmark-domains}
\end{figure}

We generate 500 matrix samples for each of the four benchmark families. Each PDE-derived sample is posed on a random
star-shaped domain whose boundary is represented by a polygon with 80
vertices. Starting from the unit circle, the radius is perturbed by several
low-frequency Fourier modes with amplitude proportional to \(0.15\), producing
smooth geometric variations across samples. The mesh size is set to
\(h=0.05\), and homogeneous Dirichlet boundary conditions are imposed on the
entire boundary. Representative computational domains are shown in
Figure~\ref{fig:benchmark-domains}.

\subsection{Anisotropic diffusion problems}

The anisotropic diffusion dataset is generated from a scalar elliptic problem
on a random two-dimensional computational domain
\(\Omega\subset\mathbb{R}^2\). The unknown \(u:\Omega\to\mathbb{R}\) is a
scalar field, and \(v\) denotes a test function in the same finite element
space. The weak form is
\begin{equation}\label{eq:anisotropic-diffusion-form}
    a(u,v)
    =
    \int_{\Omega}
    (K\nabla u)\cdot \nabla v \, dx ,
\end{equation}
where \(K\in\mathbb{R}^{2\times 2}\) is the diffusion tensor. In this dataset,
\(K\) is diagonal:
\begin{equation}\label{eq:anisotropic-diffusion-tensor}
    K
    =
    \begin{pmatrix}
        k_1 & 0\\
        0 & k_2
    \end{pmatrix},
    \qquad
    k_1\sim \mathcal{U}(1,10),
    \qquad
    k_2\sim \mathcal{U}(10^{-7},10^{-6}).
\end{equation}
Here \(\mathcal{U}(a,b)\) denotes the uniform distribution on \([a,b]\). This
choice yields strongly anisotropic diffusion, with a contrast of several
orders of magnitude between the two coordinate directions.

The problem is discretized using the continuous Lagrange finite element space
of degree two \cite{ciarlet2002finite},
\begin{equation}\label{eq:anisotropic-diffusion-space}
    V_h = \mathrm{CG}_2(\Omega),
\end{equation}
where \(\mathrm{CG}_2\) denotes the space of continuous piecewise quadratic
functions. Homogeneous Dirichlet boundary conditions are imposed on the entire
boundary:
\begin{equation}\label{eq:anisotropic-diffusion-bc}
    u=0\quad \text{on }\partial\Omega .
\end{equation}
The resulting stiffness matrix is SPD and reflects both the irregular domain
geometry and the strong directional anisotropy of the diffusion tensor.

\subsection{Linear elasticity problems}

The elasticity dataset is generated from two-dimensional linear elasticity on
a random domain \(\Omega\subset\mathbb{R}^2\). The unknown
\(\boldsymbol{u}:\Omega\to\mathbb{R}^2\) is the displacement field, and
\(\boldsymbol{v}\) denotes a vector valued test function. We use the
vector-valued continuous Lagrange finite element space
\begin{equation}\label{eq:elasticity-space}
    V_h=[\mathrm{CG}_1(\Omega)]^2 ,
\end{equation}
where \(\mathrm{CG}_1\) denotes continuous piecewise linear elements.

The linearized strain tensor and Cauchy stress tensor are defined by
\begin{equation}\label{eq:elasticity-strain-stress}
    \varepsilon(\boldsymbol{u})
    =
    \frac{1}{2}
    \left(
        \nabla\boldsymbol{u}
        +
        \nabla\boldsymbol{u}^{T}
    \right),
    \qquad
    \sigma(\boldsymbol{u})
    =
    \lambda\,\nabla\cdot\boldsymbol{u}\,I
    +
    2\mu\,\varepsilon(\boldsymbol{u}).
\end{equation}
Here \(I\) is the \(2\times 2\) identity tensor, and \(\lambda,\mu\) are the
Lamé parameters. The bilinear form is
\begin{equation}\label{eq:elasticity-bilinear-form}
    a(\boldsymbol{u},\boldsymbol{v})
    =
    \int_{\Omega}
    \sigma(\boldsymbol{u}):\varepsilon(\boldsymbol{v})\,dx ,
\end{equation}
where ``\(:\)'' denotes the Frobenius inner product of two second-order
tensors.

The Young's modulus is fixed, and the Poisson ratio is sampled from a nearly
incompressible range:
\begin{equation}\label{eq:elasticity-material-sampling}
    E=1000,
    \qquad
    \nu\sim \mathcal{U}(0.499,0.4999).
\end{equation}
The Lamé parameters are computed as
\begin{equation}\label{eq:lame-parameters}
    \mu=\frac{E}{2(1+\nu)},
    \qquad
    \lambda=\frac{E\nu}{(1+\nu)(1-2\nu)} .
\end{equation}
As \(\nu\) approaches \(0.5\), the material becomes nearly incompressible and
\(\lambda\) becomes large, leading to increasingly ill-conditioned stiffness
matrices.

Homogeneous displacement boundary conditions are imposed on the entire
boundary:
\begin{equation}\label{eq:elasticity-boundary-condition}
    \boldsymbol{u}=(0,0)
    \quad\text{on }\partial\Omega .
\end{equation}

\subsection{Maxwell type problems}

The Maxwell type dataset is generated from an \(H(\mathrm{curl})\)
variational problem on a random domain \(\Omega\subset\mathbb{R}^2\) \cite{brezzi2008mixed}. The
unknown \(\boldsymbol{u}:\Omega\to\mathbb{R}^2\) is a vector field, and
\(\boldsymbol{v}\) denotes a vector valued test function. We use the
first-order Nedelec finite element space
\begin{equation}\label{eq:maxwell-space}
    V_h=\mathrm{N1curl}_1(\Omega),
\end{equation}
which is conforming in \(H(\mathrm{curl})\). This space is appropriate for
curl-curl type operators, for which tangential continuity is the natural
finite element continuity requirement.

The bilinear form is
\begin{equation}\label{eq:maxwell-bilinear-form}
    a(\boldsymbol{u},\boldsymbol{v})
    =
    \int_{\Omega}
    \left(
        \mathrm{curl}\,\boldsymbol{u}\,
        \mathrm{curl}\,\boldsymbol{v}
        +
        \boldsymbol{u}\cdot\boldsymbol{v}
    \right)\,dx .
\end{equation}
In two dimensions, \(\mathrm{curl}\,\boldsymbol{u}\) is scalar-valued for a
vector field \(\boldsymbol{u}\). The first term corresponds to the curl-curl
operator, while the second is a vector mass term. The mass term removes the
nullspace associated with the pure curl-curl operator and yields a positive
definite matrix after boundary conditions are imposed.

We impose a homogeneous tangential boundary condition on the boundary,

\begin{equation}\label{eq:maxwell-boundary-condition}
    \boldsymbol{u} \times \boldsymbol{n} = 0 \quad \text{on } \partial\Omega.
\end{equation}
This problem has an algebraic structure distinct from scalar diffusion and
vector-valued elasticity, and is therefore used to assess the method beyond
standard \(H^1\)-conforming discretizations.

\subsection{Synthetic SPD test problems}

In addition to the PDE-derived benchmarks, we include an algebraically
generated synthetic SPD test problem. This benchmark is used to evaluate the
method on sparse matrices that are not associated with a specific finite
element discretization.

For each sample, we first generate a sparse random matrix
\(M\in\mathbb{R}^{n\times n}\) with density
\(3\times 10^{-4}\),where the matrix size is sampled from \(n\in\{2560,\ldots,5120\}\). The nonzero entries of \(M\) are sampled from \([-1,1]\). To increase the
conditioning difficulty, we apply a diagonal scaling:
\begin{equation}\label{eq:synthetic-scaled-random-matrix}
    \widetilde M = D M,
    \qquad
    D=\operatorname{diag}(s_1,\ldots,s_n),
\end{equation}
where the scaling factors are linearly spaced between \(1\) and \(\epsilon\).
In the implementation, \(\epsilon = 10^{-5}\). The final matrix is constructed as
\begin{equation}\label{eq:synthetic-spd-matrix}
    A=\widetilde M^T\widetilde M+\epsilon I .
\end{equation}
This construction guarantees that \(A\) is symmetric positive definite, while
the diagonal scaling introduces a wide range of row and column magnitudes and
thereby makes the resulting linear systems more challenging. Unlike the
PDE-derived problems, this benchmark does not involve a mesh, geometric
domain, or boundary condition; the matrix is defined entirely by its
algebraic construction.

\subsection{Mixed studies}

The mixed dataset combines algebraically generated SPD matrices with
PDE-derived matrices. It consists of four groups:
\[
\left\{
\begin{array}{l}
\text{Anisotropic diffusion problems},\\
\text{Linear elasticity problems},\\
\text{Maxwell type problems},\\
\text{Synthetic SPD test problems}.
\end{array}
\right.
\]
In the implementation, 800 samples are generated in total, with 200 samples
from each group.

\section{Numerical Results}

\subsection{Experimental environment and solver settings}

All experiments are conducted on the benchmark matrices described in the
previous section. The implementation uses PyTorch for GNN inference, SciPy for
sparse matrix storage and Krylov solvers, and PyAMG for smoothed aggregation
AMG construction. The numerical benchmarks were run on a server with 18 virtual CPUs on an Intel Xeon Platinum 8374C processor (2.70 GHz), 120 GB of system memory, and NVIDIA A800 GPU with 80 GB of device memory.

The GNN used in the experiments follows the encoder--processor--decoder architecture described in Section~3.2. Unless otherwise specified, the node and edge encoders, the node decoder, and the edge decoder are all two-layer MLPs with hidden dimension \(16\). The processor contains four message-passing layers. Node, edge, and message updates use two-layer MLPs with hidden dimension \(16\), layer normalization in the update MLPs, additive message aggregation, message normalization, and residual updates for both node and edge states.

All methods are evaluated as preconditioners for GMRES. For each test matrix
\(A\), the linear system is solved to the relative residual tolerance
\begin{equation}\label{eq:gmres-relative-tolerance}
    \frac{\|b-Ax\|_2}{\|b\|_2}<10^{-8}.
\end{equation}
The GMRES restart parameter is set to \(50\). For all AMG-based preconditioners, we use a V-cycle.
The pre- and post-smoothers are both damped Jacobi relaxation with three
iterations and damping parameter \(\omega=0.66\).

We compare the following methods. The first baseline is the default PyAMG
smoothed aggregation method, denoted by SA-AMG. The second baseline is
adaptive smoothed aggregation, denoted by Adaptive-SA, with the number of
adaptive candidates set to \(6\). The proposed method first generates a
candidate matrix \(B_\theta\) using the GNN and then calls the PyAMG smoothed
aggregation setup with these learned candidates. For each dataset, we test an
in-domain GNN model trained on the same matrix family, denoted by GNN(Org),
and a model trained on the mixed dataset, denoted by GNN(Mix). For the
anisotropic diffusion benchmark, we also include the variant trained with the
\(P_{SA}\)-based objective, denoted by GNN(Psa).

For each benchmark, we report the number of GMRES iterations, setup time,
solve time, and total time. For GNN-based methods, the setup time includes
both GNN inference and the subsequent AMG hierarchy construction.

\subsection{Effect of the number of candidate vectors}

We first study the effect of the number of learned candidate vectors. This
experiment is performed on the anisotropic diffusion benchmark. The output
dimension of the GNN is varied as
\begin{equation}\label{eq:candidate-vector-counts}
    k\in\{3,6,9\},
\end{equation}
where \(k\) is the number of candidate vectors in \(B_\theta\). The results
are averaged over 100 test samples and are reported in
Table~\ref{tab:node-output-feature-dim}.

\begin{table}[htbp]
    \centering
    \caption{Effect of the number of candidate vectors on the anisotropic
    diffusion benchmark.}
    \label{tab:node-output-feature-dim}
    \begin{tabular}{c|c|c|c|c}
        \hline
        \(k\)  & Iterations
        & Setup time (s) & Solve time (s) & Total time (s) \\
        \hline
        3 & 205.85 & 0.071 & 0.904 & 0.975 \\
        6 & 138.35 & 0.103 & 0.785 & 0.888 \\
        9 & 114.40 & 0.178 & 0.992 & 1.170 \\
        \hline
    \end{tabular}
\end{table}

Increasing \(k\) improves the expressive capacity of the learned candidate
space and reduces the average GMRES iteration count. However, a larger
candidate space also increases the cost of the SA-AMG setup. In this
experiment, \(k=9\) yields the smallest iteration count, but its setup time
and total time are higher than those for \(k=6\). The choice \(k=6\) therefore
provides the best overall balance between convergence improvement and
computational cost.

This observation is consistent with standard AMG intuition. For
two-dimensional problems, a small number of candidate vectors is often
sufficient to represent the dominant smooth error components. In particular,
six candidate vectors provide adequate local approximation capacity for the
benchmark considered here, while avoiding the additional cost associated with
a larger tentative interpolation space. We therefore use \(k=6\) in the
remaining benchmark experiments.

\subsection{Results on Anisotropic diffusion problems}

\begin{figure}[htbp]
    \centering
    \includegraphics[width=\textwidth]{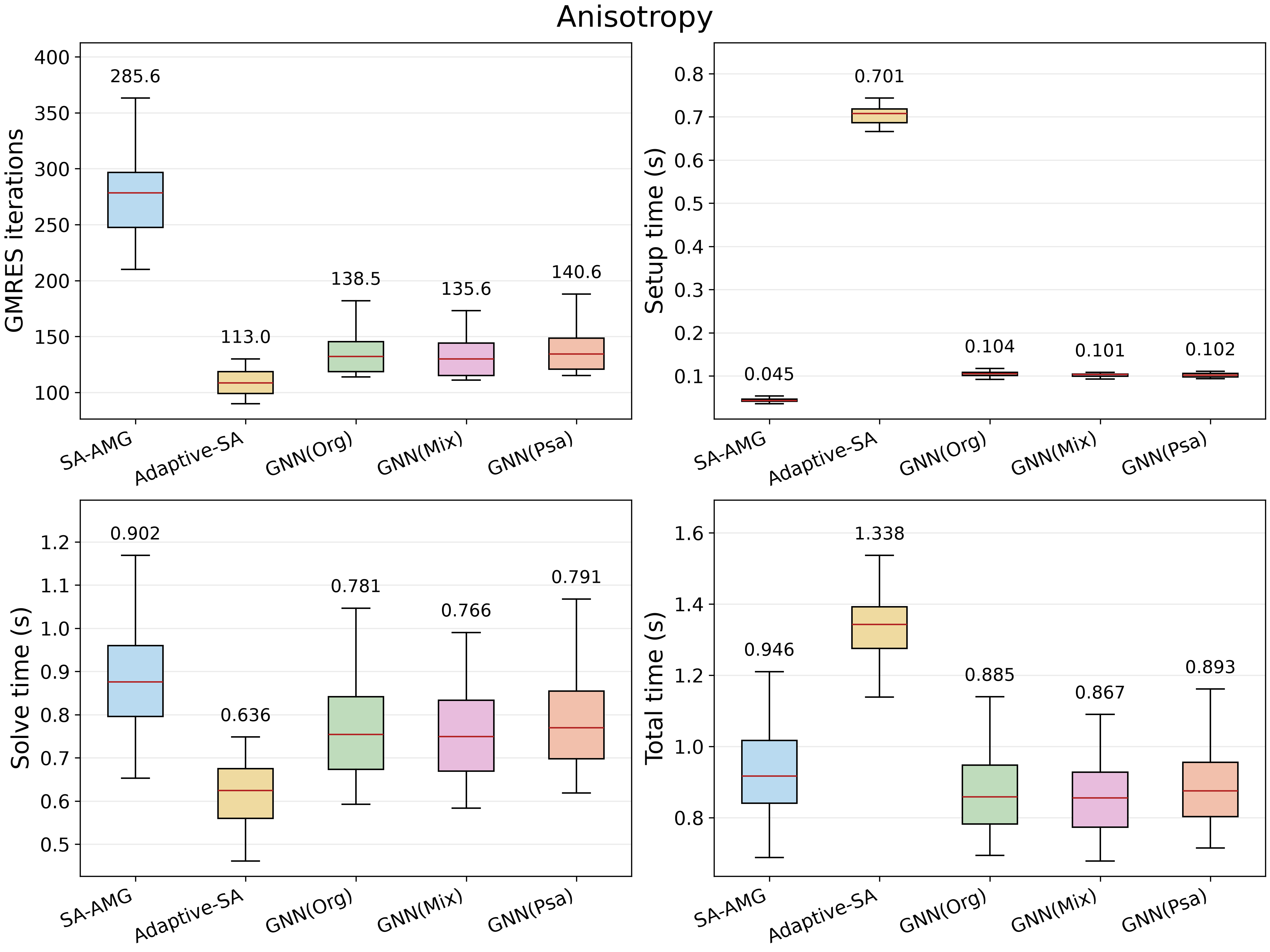}
    \caption{Results on the Anisotropic diffusion benchmark.}
    \label{fig:anisotropy-results}
\end{figure}

Figure~\ref{fig:anisotropy-results} reports the results on the anisotropic
diffusion benchmark. The learned candidates substantially reduce the GMRES
iteration count compared with the default SA-AMG baseline. Compared with
Adaptive-SA, the GNN-based methods require slightly more iterations, but their
lower setup cost leads to smaller total time.

An important observation is that GNN(Psa) and GNN(Org) give nearly
indistinguishable performance. Their average iteration counts are \(140.6\)
and \(138.5\), respectively, and their total times are also very close. This
suggests that the more SA-AMG-aware training objective does not yield a
noticeable improvement over the candidate-space surrogate loss in
\eqref{eq:candidate-space-surrogate-loss}.

Since direct training with the true \(P_{SA}\) used in the full SA-AMG
hierarchy is computationally difficult, the GNN(Psa) variant uses a reduced
\(P_{SA}\)-based construction as a tractable approximation to the final
smoothed prolongation space. When \(k=6\), this reduced prolongator has size
\(P_{SA}\in\mathbb{R}^{n\times 60}\). Although it is not identical to the
actual prolongator produced by the full SA-AMG setup, it incorporates
aggregation and prolongation smoothing and is therefore closer to the final
SA-AMG interpolation than the dense candidate matrix \(B_\theta\).

Even with this closer \(P_{SA}\)-based surrogate, the resulting model does not
show a clear optimization benefit over the simpler candidate-space loss. This supports the use of the candidate-space loss in \eqref{eq:candidate-space-surrogate-loss}: it achieves comparable performance
with lower computational cost and better training stability.

\subsection{Results on Linear elasticity problems}

\begin{figure}[htbp]
    \centering
    \includegraphics[width=\textwidth]{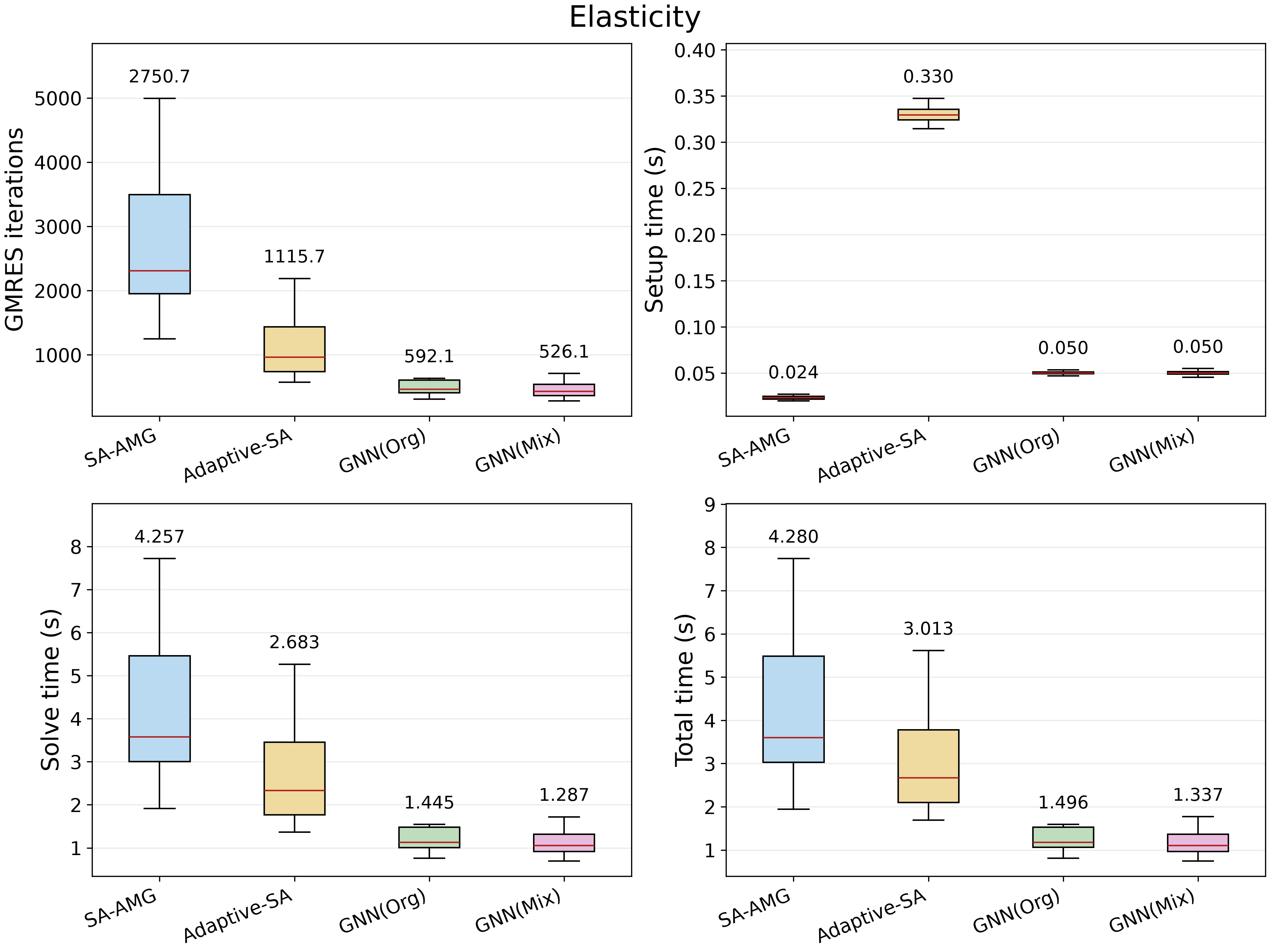}
    \caption{Results on the Linear elasticity benchmark.}
    \label{fig:elasticity-results}
\end{figure}

Figure~\ref{fig:elasticity-results} shows the results on the linear elasticity
benchmark. This problem is challenging because the Poisson ratio is sampled
near the incompressible limit. The GNN enhanced methods significantly reduce
both the GMRES iteration count and the total solution time compared with
SA-AMG and Adaptive-SA.

\subsection{Results on Maxwell type problems}

\begin{figure}[htbp]
    \centering
    \includegraphics[width=\textwidth]{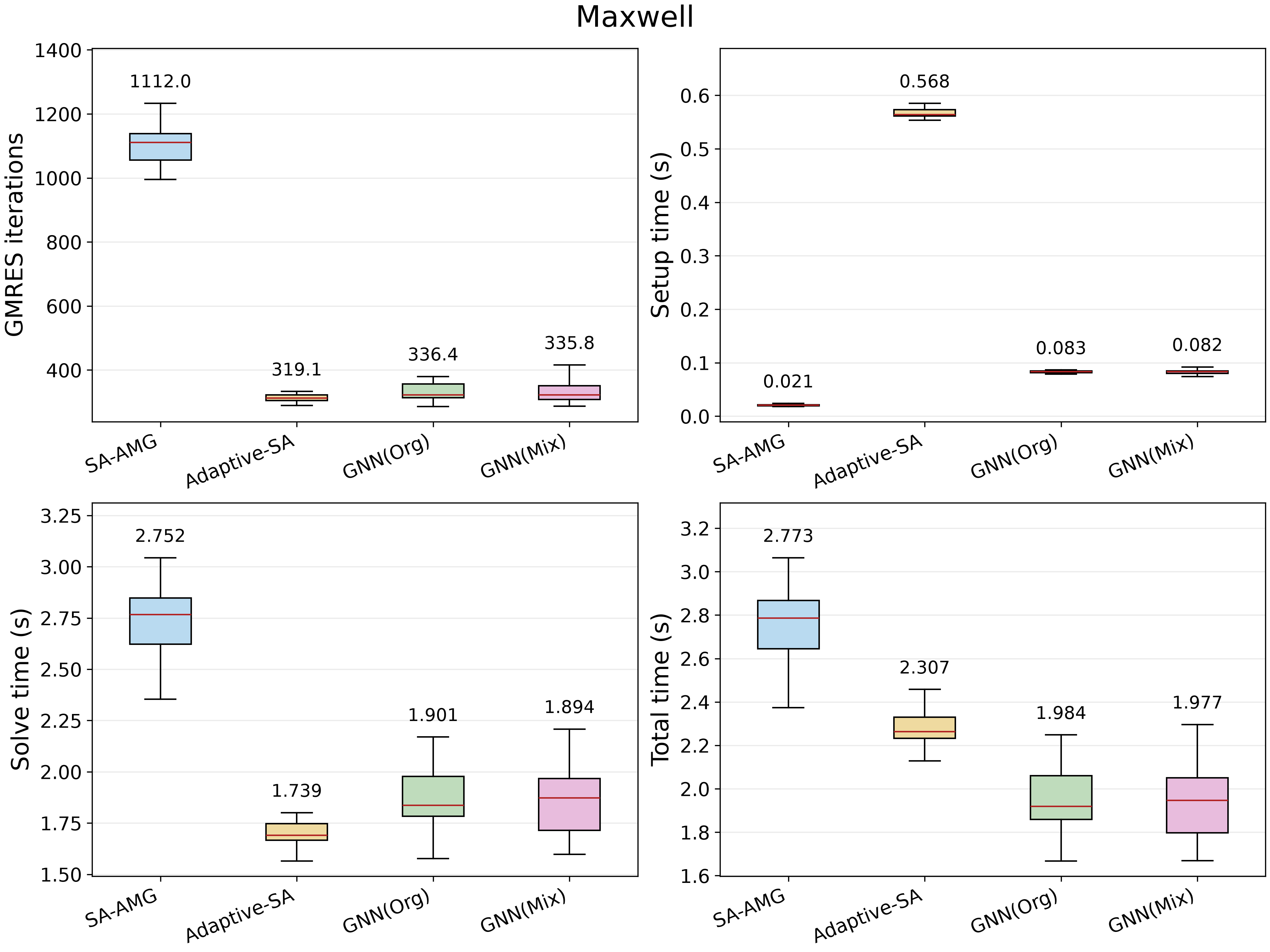}
    \caption{Results on the Maxwell type benchmark.}
    \label{fig:maxwell-results}
\end{figure}

Figure~\ref{fig:maxwell-results} presents the results on the Maxwell type
benchmark. The GNN enhanced methods substantially reduce the iteration count and
also improve the total time.

\subsection{Results on Synthetic SPD test problems}

\begin{figure}[htbp]
    \centering
    \includegraphics[width=\textwidth]{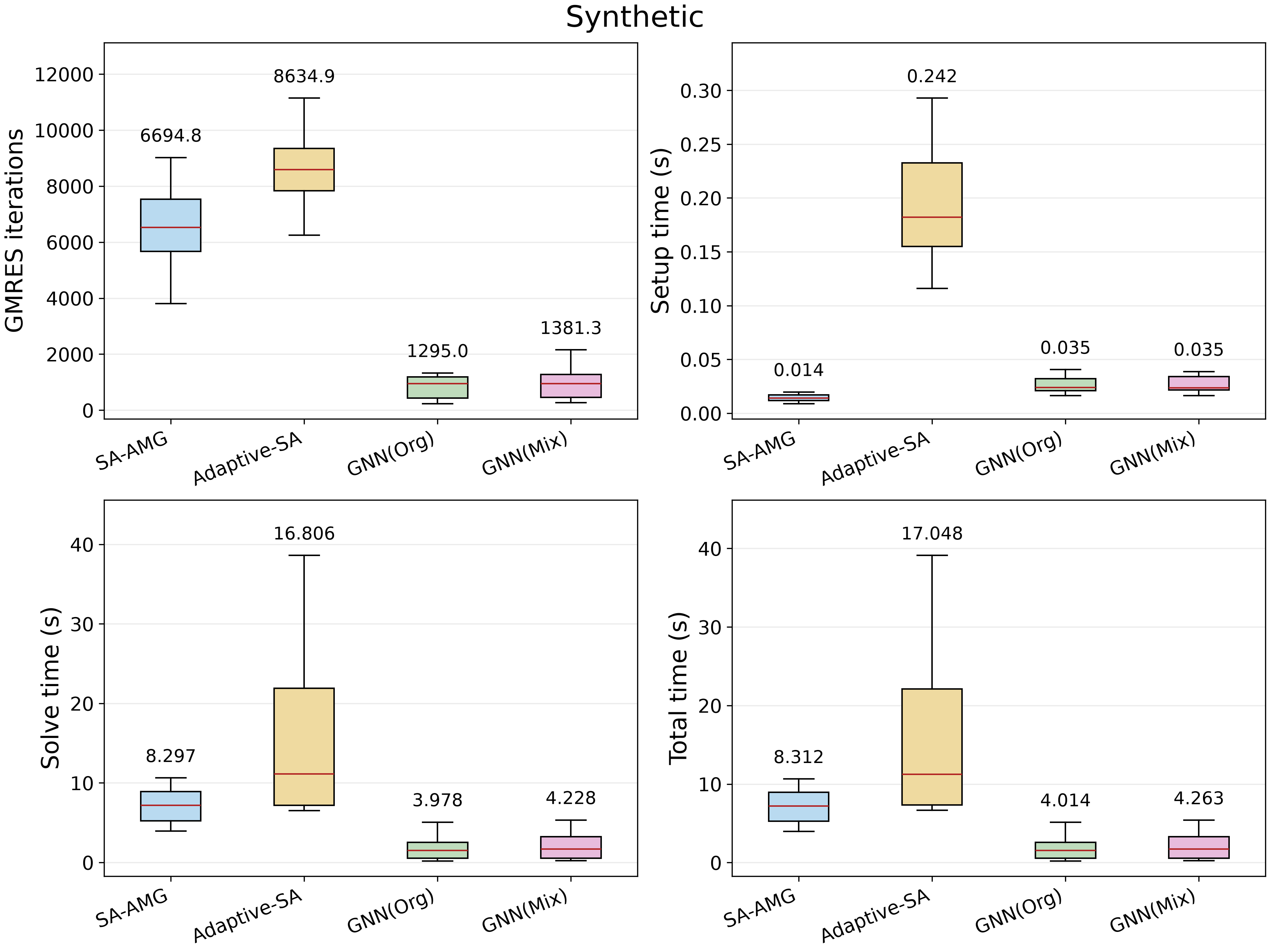}
    \caption{Results on the Synthetic SPD benchmark.}
    \label{fig:synthetic-results}
\end{figure}

Figure~\ref{fig:synthetic-results} shows the results on the synthetic SPD test
problems. This benchmark is fully algebraic and is not derived from a finite element discretization. Although the matrix sizes are smaller than those in
the PDE-derived benchmarks, all methods require substantially more GMRES
iterations. This suggests that standard AMG components, which are often
designed and tuned for PDE-like operators, are less robust on these randomly
generated algebraic matrices.

A notable observation is that the classical adaptive method does not improve
convergence on this dataset. In fact, Adaptive-SA requires more iterations on
average than the default SA-AMG baseline. This indicates that the adaptively generated candidate
vectors are not necessarily more effective than the default constant candidate
for this class of random SPD matrices.

In contrast, the GNN-generated candidate spaces provide stable improvement.
Both GNN(Org) and GNN(Mix) converge on all test samples and reduce the
average iteration count by a large margin compared with the classical
baselines. This demonstrates that the learned candidates can capture useful
algebraic information even when the matrix has no explicit PDE origin.

\subsection{Effect of network size on the synthetic SPD benchmark}

We further examine the effect of GNN model size on the synthetic SPD benchmark. This benchmark is used because the effect of model capacity can be
less visible on structured PDE-derived problems. In such problems, AMG is
already a highly effective preconditioning framework, and even imperfect
candidate vectors may still lead to a useful hierarchy after aggregation,
prolongation smoothing, and Galerkin coarse-grid construction. Moreover, the
GNN only needs to identify candidate directions that approximate the
algebraically smooth error space, rather than the full prolongation operator.
Once these directions are captured, the subsequent SA-AMG setup can still
produce an effective preconditioner.

The synthetic SPD benchmark provides a more sensitive test case for this ablation. Since these matrices are generated purely algebraically and contain
no explicit geometric or PDE structure, the learned candidate space has a more
visible effect on the resulting convergence behavior.

\begin{figure}[t]
    \centering
    \includegraphics[width=0.5\textwidth]{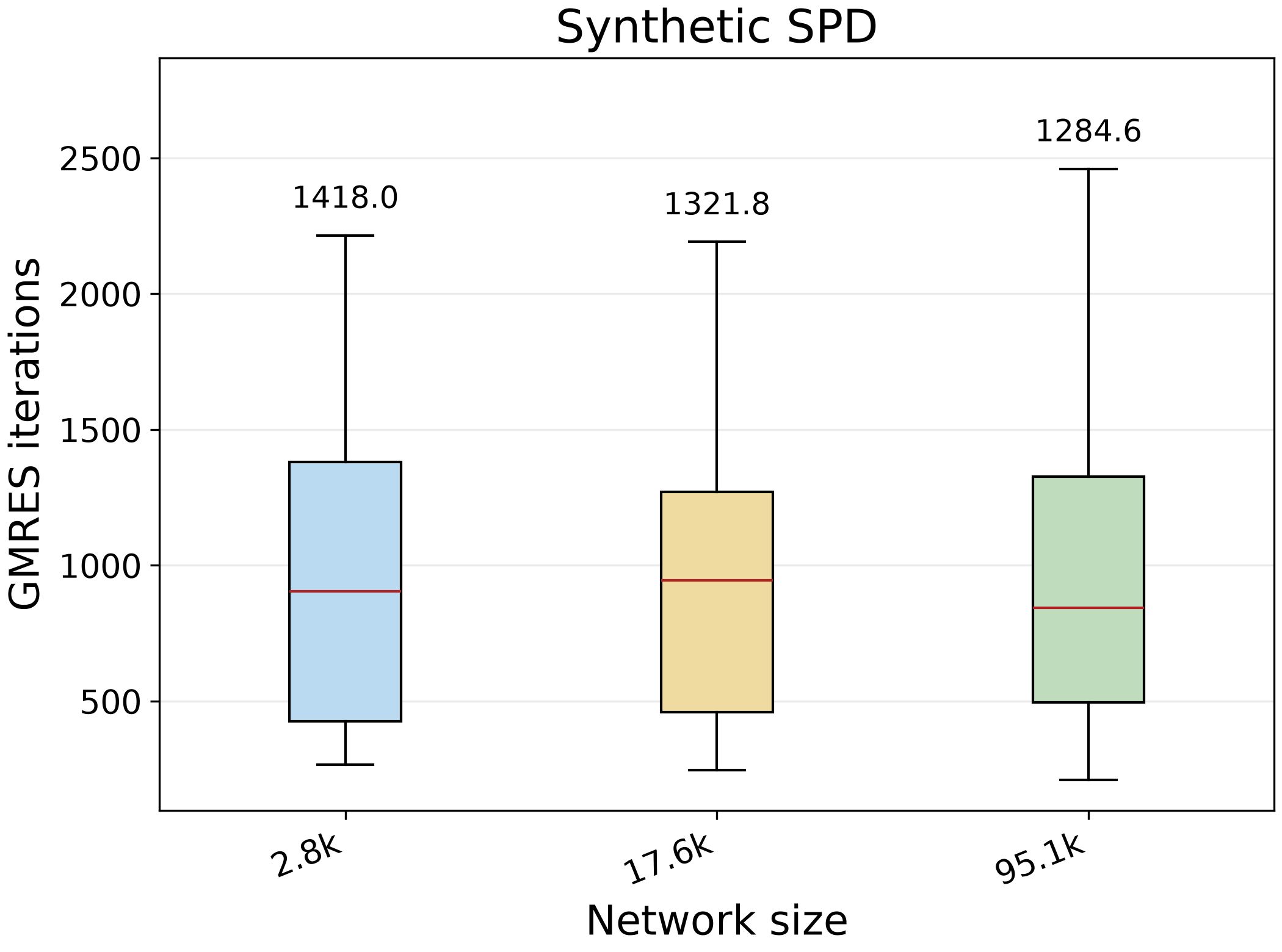}
    \caption{Effect of GNN model size on the synthetic SPD benchmark. The
    horizontal axis reports the number of trainable GNN parameters, and the
    vertical axis reports GMRES iteration counts.}
    \label{fig:synthetic-architecture-size}
\end{figure}

Figure~\ref{fig:synthetic-architecture-size} compares three GNN architectures
with approximately \(2.8\times 10^3\), \(1.76\times 10^4\), and
\(9.51\times 10^4\) trainable parameters. The corresponding average GMRES
iteration counts are \(1418.0\), \(1321.8\), and \(1284.6\), respectively.
Increasing the network size consistently reduces the average iteration count,
with a relative reduction of about \(9.41\%\) from the smallest to the largest
model. The improvement is moderate, suggesting that larger models provide
additional expressive capacity, but with diminishing returns.

\subsection{Generalization to unseen problem sizes}
\label{sec:problem-size-results}

\begin{figure}[htbp]
    \centering
    \includegraphics[width=\textwidth]{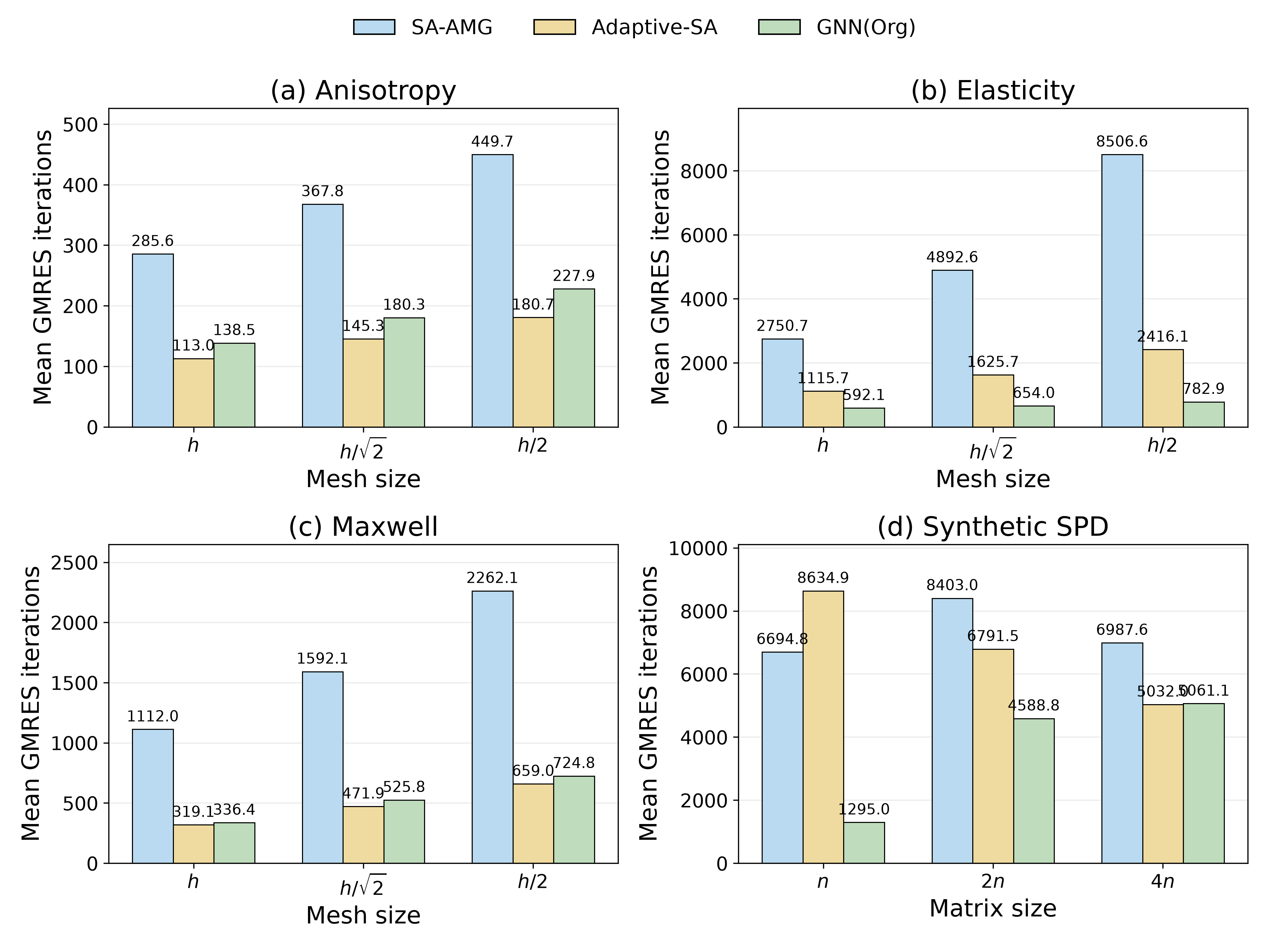}
    \caption{Cross-scale generalization: mean GMRES
    iteration counts for (a) anisotropic diffusion, (b) linear elasticity,
    (c) Maxwell-type problems, and (d) synthetic SPD problems.
    GNN(Org) is trained only at \(h\) or \(n\) and evaluated at larger
    problem sizes with fixed model parameters.}
    \label{fig:iterations-by-scale}
\end{figure}

Each GNN(Org) model is trained only at the coarsest mesh size \(h\) or
baseline matrix size \(n\), and is applied without retraining to the
unseen sizes \(h/\sqrt{2}\) and \(h/2\), or \(2n\) and \(4n\),
respectively. As shown in Figure~\ref{fig:iterations-by-scale}, the
GNN(Org) iteration counts increase under mesh refinement for all three
PDE benchmarks, but the growth remains within an acceptable range
relative to the increases observed for the classical baselines under
the same mesh refinement. The retained iteration advantage indicates
strong cross-scale generalization on these PDE benchmarks, particularly
for elasticity. The random SPD benchmark exhibits weaker cross-scale
generalization, with a more pronounced increase in iteration counts.
Nevertheless, GNN(Org) still requires fewer iterations than SA-AMG at
the larger sizes, and its count at \(4n\) remains comparable to Adaptive-SA.

\subsection{Amortized savings including training cost}
\label{sec:amortized-training-cost}

For applications requiring the solution of many linear systems from the
considered problem families, the training cost can be amortized over
repeated use of the learned model. We use GNN(Mix) trained for \(200\)
epochs, with a training time of \(5342\) seconds. Let
\(\bar T_{\mathrm{Adaptive}}\) and \(\bar T_{\mathrm{Mix}}\) denote
the measured mean setup-plus-solve times for Adaptive-SA and GNN(Mix),
respectively, with GNN inference included in the latter. For \(N\)
systems, each requiring a separate AMG setup, the estimated cumulative
times are \(N\bar T_{\mathrm{Adaptive}}\) and
\(5342+N\bar T_{\mathrm{Mix}}\). The resulting percentage saving is
\begin{equation}\label{eq:amortized-savings}
    \eta(N)=
    \frac{N(\bar T_{\mathrm{Adaptive}}-\bar T_{\mathrm{Mix}})-5342}
         {N\bar T_{\mathrm{Adaptive}}}\times100\%.
\end{equation}
Each row of Table~\ref{tab:amortized-savings} evaluates a separate workload
from one problem family and charges the full training time once to that
workload.

The estimated savings are positive for all four families at
\(N=20{,}000\) and increase as the training cost is spread over more
systems. A workload of \(20{,}000\) systems need not be large
in applications involving repeated linear solves, where systems accumulate
over time steps, nonlinear iterations, or parameter samples. At \(N=120{,}000\), the savings reach \(31.83\%\),
\(54.16\%\), \(12.37\%\), and \(74.73\%\) for anisotropic
diffusion, elasticity, Maxwell-type, and synthetic SPD problems,
respectively. These estimates indicate that repeated use of GNN(Mix) can
yield substantial cumulative savings relative to Adaptive-SA even after
accounting for the model's training cost.

\begin{table}[htbp]
    \centering
    \caption{Estimated cumulative time savings (\%) of
    GNN(Mix) relative to Adaptive-SA, including a one-time training cost
    of \(5342\) seconds for \(200\) epochs.}
    \label{tab:amortized-savings}
    \begin{tabular}{lrrrrr}
        \toprule
        & \multicolumn{5}{c}{Number of systems \(N\)}\\
        \cmidrule(lr){2-6}
        Problem & \(20{,}000\) & \(40{,}000\) & \(60{,}000\)
                & \(80{,}000\) & \(120{,}000\)\\
        \midrule
        Anisotropic diffusion & 15.19 & 25.18 & 28.50 & 30.17 & 31.83\\
        Elasticity            & 46.77 & 51.20 & 52.68 & 53.42 & 54.16\\
        Maxwell-type          &  2.72 &  8.51 & 10.44 & 11.41 & 12.37\\
        Synthetic SPD         & 73.43 & 74.21 & 74.47 & 74.60 & 74.73\\
        \bottomrule
    \end{tabular}
    \par\smallskip
\end{table}

\section{Conclusion}

In this work, we proposed a projection based learning framework for generating
candidate vectors in smoothed aggregation AMG. The main idea is to use a GNN
to infer a finest-level candidate matrix \(B_\theta\) from the matrix-induced
graph \(\mathcal{G}(A)\), and then pass these learned candidates to the
standard PyAMG smoothed aggregation setup. The AMG hierarchy itself, including
strength of connection construction, aggregation, candidate fitting,
prolongation smoothing, Galerkin coarse grid construction, and relaxation, is
kept unchanged. Thus, the learned component modifies only the candidate
information injected into the first level of the AMG hierarchy.

On the theoretical side, we related the learned candidate space to AMG
approximation properties. Although a natural objective can be defined on the
final smoothed prolongator \(P_{SA}\), direct training with this objective is
computationally expensive and numerically less stable. We therefore introduced
a candidate-space surrogate loss based on the \(A\)-orthogonal projection onto
\(\operatorname{Range}(B_\theta)\). On the anisotropic diffusion benchmark,
GNN(Org) and GNN(Psa) give nearly identical performance, with average GMRES
iteration counts of \(138.5\) and \(140.6\), respectively. This supports the
use of the cheaper candidate-space surrogate.

The proposed method improves AMG preconditioned GMRES across all benchmarks.
Compared with default SA-AMG, the best GNN enhanced model reduces the average
GMRES iteration count by \(52.5\%\) on anisotropic diffusion, \(80.9\%\) on
linear elasticity, \(69.8\%\) on Maxwell type problems, and \(80.7\%\) on
synthetic SPD matrices. The corresponding total time reductions are
\(8.3\%\), \(68.8\%\), \(28.7\%\), and \(51.7\%\), respectively.

Compared with Adaptive-SA, the GNN enhanced method also achieves lower total
time on all four benchmarks. The total time reductions are \(35.2\%\),
\(55.6\%\), \(14.3\%\), and \(76.5\%\) on anisotropic diffusion, linear
elasticity, Maxwell type, and synthetic SPD problems, respectively. On the
elasticity and synthetic SPD benchmarks, the GNN candidates also reduce the
iteration counts by \(52.8\%\) and \(85.0\%\), respectively. On anisotropic
diffusion and Maxwell type problems, Adaptive-SA gives slightly fewer
iterations, but its larger setup cost leads to higher total time.

The mixed data model further demonstrates good generalization. Trained on only
800 mixed samples from four matrix families, GNN(Mix) transfers well to the
anisotropic diffusion, elasticity, Maxwell type, and synthetic SPD benchmarks.
Its performance is comparable to, and in several cases better than, that of
the corresponding in-domain models. This suggests that the network is not
merely memorizing a single PDE family, but learning a more intrinsic mapping
from the matrix graph to useful near-nullspace or algebraically smooth
candidate vectors.

GNN(Org) performed well at both larger test sizes without retraining. The same GNN(Mix) model was effective
across all four problem families and their sampled geometries and
coefficient values, providing further evidence of the method's ability
to generalize. With a separate AMG setup for each system, GNN(Mix)
yielded estimated cumulative time savings relative to Adaptive-SA at
\(20{,}000\) solves in each family, even after accounting for the
one-time training cost. The estimated savings increased with workload
size, reaching \(74.73\%\) for synthetic SPD problems at \(120{,}000\)
solves.

Several directions remain for future work. Although the elasticity and
Maxwell type examples are vector valued problems, the present implementation
treats the assembled operators as scalar sparse matrices. A natural extension
is to use block-aware graph representations, in which each node corresponds to
a physical mesh point with multiple degrees of freedom and each edge carries a
matrix block. Such a representation could better preserve vector coupling,
rigid-body modes, and other problem specific near-nullspace structures.
Another direction is to extend the learning framework beyond the finest level,
so that candidate information can be generated or refined recursively on
coarse levels.

\section{Data availability}
The code and scripts used to generate and analyse the data for this study are publicly available at \url{https://github.com/qczlyb/GNN_B.git}. All results presented in this paper can be reproduced using the materials provided in this repository.
\bibliographystyle{siamplain}
\bibliography{references}

@book{saad2003iterative,
  author = {Saad, Yousef},
  title = {Iterative Methods for Sparse Linear Systems},
  publisher = {SIAM},
  address = {Philadelphia},
  edition = {2nd},
  year = {2003}
}

@book{barrett1994templates,
  author = {Barrett, Richard and Berry, Michael and Chan, Tony F. and Demmel, James and Donato, June and Dongarra, Jack and Eijkhout, Victor and Pozo, Roldan and Romine, Charles and Van der Vorst, Henk},
  title = {Templates for the Solution of Linear Systems: Building Blocks for Iterative Methods},
  publisher = {SIAM},
  address = {Philadelphia},
  year = {1994}
}

@book{briggs2000multigrid,
  author = {Briggs, William L. and Henson, Van Emden and McCormick, Steve F.},
  title = {A Multigrid Tutorial},
  publisher = {SIAM},
  address = {Philadelphia},
  edition = {2nd},
  year = {2000}
}

@book{mccormick1987multigrid,
  editor = {McCormick, Stephen F.},
  title = {Multigrid Methods},
  series = {Frontiers in Applied Mathematics},
  volume = {3},
  publisher = {SIAM},
  address = {Philadelphia},
  year = {1987}
}

@incollection{ruge1987algebraic,
  author = {Ruge, John W. and St{\"u}ben, Klaus},
  title = {Algebraic Multigrid},
  booktitle = {Multigrid Methods},
  editor = {McCormick, Stephen F.},
  series = {Frontiers in Applied Mathematics},
  volume = {3},
  publisher = {SIAM},
  address = {Philadelphia},
  year = {1987},
  pages = {73--130}
}

@article{xu2017algebraic,
  author = {Xu, Jinchao and Zikatanov, Ludmil},
  title = {Algebraic Multigrid Methods},
  journal = {Acta Numer.},
  volume = {26},
  pages = {591--721},
  year = {2017},
  doi = {10.1017/S0962492917000083}
}

@article{stuben2001review,
  author = {St{\"u}ben, Klaus},
  title = {A Review of Algebraic Multigrid},
  journal = {J. Comput. Appl. Math.},
  volume = {128},
  pages = {281--309},
  year = {2001},
  doi = {10.1016/S0377-0427(00)00516-1}
}

@article{vanvek1996algebraic,
  author = {Van{\v{e}}k, Petr and Mandel, Jan and Brezina, Marian},
  title = {Algebraic Multigrid by Smoothed Aggregation for Second and Fourth Order Elliptic Problems},
  journal = {Computing},
  volume = {56},
  pages = {179--196},
  year = {1996},
  doi = {10.1007/BF02238511}
}

@article{brezina2004adaptive,
  author = {Brezina, Marian and Falgout, R. and MacLachlan, Scott and Manteuffel, T. and McCormick, S. and Ruge, J.},
  title = {Adaptive Smoothed Aggregation ({$\alpha$}{SA})},
  journal = {SIAM J. Sci. Comput.},
  volume = {25},
  pages = {1896--1920},
  year = {2004},
  doi = {10.1137/S1064827502418598}
}

@article{brezina2005adaptive,
  author = {Brezina, Marian and Falgout, Robert and MacLachlan, Scott and Manteuffel, Tom and McCormick, Steve and Ruge, John},
  title = {Adaptive Smoothed Aggregation ({$\alpha$}{SA}) Multigrid},
  journal = {SIAM Rev.},
  volume = {47},
  pages = {317--346},
  year = {2005},
  doi = {10.1137/050626272}
}

@article{brezina2010towards,
  author = {Brezina, Marian and Manteuffel, T. and McCormick, S. and Ruge, J. and Sanders, Geoffrey},
  title = {Towards Adaptive Smoothed Aggregation ({$\alpha$}{SA}) for Nonsymmetric Problems},
  journal = {SIAM J. Sci. Comput.},
  volume = {32},
  pages = {14--39},
  year = {2010},
  doi = {10.1137/080727336}
}

@article{brandt2011bootstrap,
  author = {Brandt, Achi and Brannick, James and Kahl, Karsten and Livshits, Irene},
  title = {Bootstrap {AMG}},
  journal = {SIAM J. Sci. Comput.},
  volume = {33},
  pages = {612--632},
  year = {2011},
  doi = {10.1137/090752973}
}

@article{brandt2015bootstrap,
  author = {Brandt, Achi and Brannick, James and Kahl, Karsten and Livshits, Ira},
  title = {Bootstrap Algebraic Multigrid: Status Report, Open Problems, and Outlook},
  journal = {Numer. Math. Theory Methods Appl.},
  volume = {8},
  pages = {112--135},
  year = {2015},
  doi = {10.4208/nmtma.2015.w06si}
}

@inproceedings{chen2025graph,
  author = {Chen, Jie},
  title = {Graph Neural Preconditioners for Iterative Solutions of Sparse Linear Systems},
  booktitle = {Proceedings of the Thirteenth International Conference on Learning Representations ({ICLR})},
  year = {2025},
  url = {https://openreview.net/forum?id=Tkkrm3pA35}
}

@article{trifonov2026learning,
  author = {Trifonov, Vladislav and Rudikov, Alexander and Iliev, Oleg and Laevsky, Yuri M. and Oseledets, Ivan and Muravleva, Ekaterina},
  title = {Learning from Linear Algebra: A Graph Neural Network Approach to Preconditioner Design for Conjugate Gradient Solvers},
  journal = {Comput. Methods Appl. Math.},
  volume = {26},
  year = {2026},
  doi = {10.1515/cmam-2025-0170}
}

@inproceedings{li2026learning,
  author = {Li, Zhehao and Lyu, Kangbo and Li, Yixuan and Du, Tao and Liu, Ligang},
  title = {Learning Sparse Approximate Inverse Preconditioners for Conjugate Gradient Solvers on {GPUs}},
  booktitle = {Advances in Neural Information Processing Systems},
  volume = {38},
  pages = {25341--25363},
  year = {2025}
}

@article{kopanivcakova2025deeponet,
  author = {Kopani{\v{c}}{\'a}kov{\'a}, Alena and Karniadakis, George Em},
  title = {{DeepONet} Based Preconditioning Strategies for Solving Parametric Linear Systems of Equations},
  journal = {SIAM J. Sci. Comput.},
  volume = {47},
  pages = {C151--C181},
  year = {2025},
  doi = {10.1137/24M162861X}
}

@article{kopanivcakova2025leveraging,
  author = {Kopani{\v{c}}{\'a}kov{\'a}, Alena and Lee, Youngkyu and Karniadakis, George Em},
  title = {Leveraging Operator Learning to Accelerate Convergence of the Preconditioned Conjugate Gradient Method},
  journal = {Mach. Learn. Comput. Sci. Eng.},
  volume = {1},
  eid = {39},
  year = {2025},
  doi = {10.1007/s44379-025-00039-7}
}

@article{huang2022learning,
  author = {Huang, Ru and Li, Ruipeng and Xi, Yuanzhe},
  title = {Learning Optimal Multigrid Smoothers via Neural Networks},
  journal = {SIAM J. Sci. Comput.},
  volume = {45},
  pages = {S199--S225},
  year = {2022},
  doi = {10.1137/21M1430030}
}

@inproceedings{luz2020learning,
  author = {Luz, Ilay and Galun, Meirav and Maron, Haggai and Basri, Ronen and Yavneh, Irad},
  title = {Learning Algebraic Multigrid Using Graph Neural Networks},
  booktitle = {Proceedings of the 37th International Conference on Machine Learning},
  series = {Proceedings of Machine Learning Research},
  volume = {119},
  pages = {6489--6499},
  publisher = {PMLR},
  year = {2020},
  url = {https://proceedings.mlr.press/v119/luz20a.html}
}

@article{wang2023learning,
  author = {Wang, Fan and Gu, Xiang and Sun, Jian and Xu, Zongben},
  title = {Learning-Based Local Weighted Least Squares for Algebraic Multigrid Method},
  journal = {J. Comput. Phys.},
  volume = {493},
  eid = {112437},
  year = {2023},
  doi = {10.1016/j.jcp.2023.112437}
}

@misc{liu2024learning,
  author = {Liu, Yucheng and Fu, Shubin and Zhou, Yingjie and Ye, Changqing and Chung, Eric T.},
  title = {Learning a Generalized Multiscale Prolongation Operator},
  year = {2024},
  eprint = {2410.06832}
}

@misc{liu2026graph,
  author = {Liu, Yucheng and Yeung, Tak Shing Au and Chung, Eric T. and See, Simon},
  title = {Graph-Based Meshfree Multi-Scale Coarse Space Approximation for Two-Level Schwarz Methods},
  year = {2026},
  eprint = {2603.26149}
}

@inproceedings{nastorg2024multi,
  author = {Nastorg, Matthieu and Gratien, Jean-Marc and Faney, Thibault and Bucci, Michele Alessandro and Charpiat, Guillaume and Schoenauer, Marc},
  title = {Multi-Level {GNN} Preconditioner for Solving Large Scale Problems},
  booktitle = {2024 IEEE International Parallel and Distributed Processing Symposium Workshops ({IPDPSW})},
  pages = {486--495},
  publisher = {IEEE},
  year = {2024}
}

@inproceedings{rudikov2024neural,
  author = {Rudikov, Alexander and Fanaskov, Vladimir and Muravleva, Ekaterina and Laevsky, Yuri M. and Oseledets, Ivan},
  title = {Neural Operators Meet Conjugate Gradients: The {FCG-NO} Method for Efficient {PDE} Solving},
  booktitle = {Proceedings of the 41st International Conference on Machine Learning},
  series = {Proceedings of Machine Learning Research},
  volume = {235},
  pages = {42766--42782},
  publisher = {PMLR},
  year = {2024},
  url = {https://proceedings.mlr.press/v235/rudikov24a.html}
}

@inproceedings{li2023learning,
  author = {Li, Yichen and Chen, Peter Yichen and Du, Tao and Matusik, Wojciech},
  title = {Learning Preconditioners for Conjugate Gradient {PDE} Solvers},
  booktitle = {Proceedings of the 40th International Conference on Machine Learning},
  series = {Proceedings of Machine Learning Research},
  volume = {202},
  pages = {19425--19439},
  publisher = {PMLR},
  year = {2023},
  url = {https://proceedings.mlr.press/v202/li23e.html}
}

@article{moore2025graph,
  author = {Moore, Nicholas S. and Cyr, Eric C. and Ohm, Peter and Siefert, Christopher M. and Tuminaro, Raymond S.},
  title = {Graph Neural Networks and Applied Linear Algebra},
  journal = {SIAM Rev.},
  volume = {67},
  pages = {141--175},
  year = {2025},
  doi = {10.1137/23M1609786}
}

@article{benzi2002preconditioning,
  author = {Benzi, Michele},
  title = {Preconditioning Techniques for Large Linear Systems: A Survey},
  journal = {J. Comput. Phys.},
  volume = {182},
  pages = {418--477},
  year = {2002},
  doi = {10.1006/jcph.2002.7176}
}

@article{falgout2004generalizing,
  author = {Falgout, Robert D. and Vassilevski, Panayot S.},
  title = {On Generalizing the Algebraic Multigrid Framework},
  journal = {SIAM J. Numer. Anal.},
  volume = {42},
  pages = {1669--1693},
  year = {2004},
  doi = {10.1137/S0036142903429742}
}

@inproceedings{gilmer2017neural,
  author = {Gilmer, Justin and Schoenholz, Samuel S. and Riley, Patrick F. and Vinyals, Oriol and Dahl, George E.},
  title = {Neural Message Passing for Quantum Chemistry},
  booktitle = {Proceedings of the 34th International Conference on Machine Learning},
  series = {Proceedings of Machine Learning Research},
  volume = {70},
  pages = {1263--1272},
  publisher = {PMLR},
  year = {2017}
}

@misc{battaglia2018relational,
  author = {Battaglia, Peter W. and Hamrick, Jessica B. and Bapst, Victor and Sanchez-Gonzalez, Alvaro and Zambaldi, Vinicius and Malinowski, Mateusz and Tacchetti, Andrea and Raposo, David and Santoro, Adam and Faulkner, Ryan and others},
  title = {Relational Inductive Biases, Deep Learning, and Graph Networks},
  year = {2018},
  eprint = {1806.01261}
}

@misc{fey2019fast,
  author = {Fey, Matthias and Lenssen, Jan Eric},
  title = {Fast Graph Representation Learning with {PyTorch Geometric}},
  year = {2019},
  eprint = {1903.02428}
}

@article{bell2022pyamg,
  author = {Bell, Nathan and Olson, Luke N. and Schroder, Jacob},
  title = {{PyAMG}: Algebraic Multigrid Solvers in {Python}},
  journal = {J. Open Source Softw.},
  volume = {7},
  eid = {4142},
  year = {2022},
  doi = {10.21105/joss.04142}
}

@article{rathgeber2016firedrake,
  author = {Rathgeber, Florian and Ham, David A. and Mitchell, Lawrence and Lange, Michael and Luporini, Fabio and McRae, Andrew T. T. and Bercea, Gheorghe-Teodor and Markall, Graham R. and Kelly, Paul H. J.},
  title = {{Firedrake}: Automating the Finite Element Method by Composing Abstractions},
  journal = {ACM Trans. Math. Softw.},
  volume = {43},
  eid = {24},
  pagetotal = {27},
  year = {2016},
  doi = {10.1145/2998441}
}

@article{geuzaine2009gmsh,
  author = {Geuzaine, Christophe and Remacle, Jean-Fran{\c{c}}ois},
  title = {{Gmsh}: A 3-{D} Finite Element Mesh Generator with Built-In Pre- and Post-Processing Facilities},
  journal = {Internat. J. Numer. Methods Engrg.},
  volume = {79},
  pages = {1309--1331},
  year = {2009},
  doi = {10.1002/nme.2579}
}

@techreport{balay2025petsc,
  author = {Balay, Satish and Abhyankar, S. and Adams, Mark F. and Brown, Jed and Brune, P. and Buschelman, K. and Constantinescu, E. M. and Dalcin, L. and Benson, S. and Dener, A. and others},
  title = {{PETSc/TAO} Users Manual Revision 3.24},
  institution = {Argonne National Laboratory},
  address = {Argonne, IL},
  year = {2025}
}

@article{virtanen2020scipy,
  author = {Virtanen, Pauli and Gommers, Ralf and Oliphant, Travis E. and Haberland, Matt and Reddy, Tyler and Cournapeau, David and Burovski, Evgeni and Peterson, Pearu and Weckesser, Warren and Bright, Jonathan and others},
  title = {{SciPy} 1.0: Fundamental Algorithms for Scientific Computing in {Python}},
  journal = {Nat. Methods},
  volume = {17},
  pages = {261--272},
  year = {2020},
  doi = {10.1038/s41592-019-0686-2}
}

@book{ciarlet2002finite,
  author = {Ciarlet, Philippe G.},
  title = {The Finite Element Method for Elliptic Problems},
  series = {Classics in Applied Mathematics},
  volume = {40},
  publisher = {SIAM},
  address = {Philadelphia},
  year = {2002}
}

@book{brezzi2008mixed,
  author = {Boffi, Daniele and Brezzi, Franco and Demkowicz, Leszek F. and Dur{\'a}n, Ricardo G. and Falk, Richard S. and Fortin, Michel},
  title = {Mixed Finite Elements, Compatibility Conditions, and Applications},
  series = {Lecture Notes in Mathematics},
  volume = {1939},
  publisher = {Springer},
  address = {Berlin},
  year = {2008},
  doi = {10.1007/978-3-540-78319-0}
}

@inproceedings{hausner2025learning,
  author = {H{\"a}usner, Paul and Juscafresa, Aleix Nieto and Sj{\"o}lund, Jens},
  title = {Learning Incomplete Factorization Preconditioners for {GMRES}},
  booktitle = {Proceedings of the 6th Northern Lights Deep Learning Conference ({NLDL})},
  series = {Proceedings of Machine Learning Research},
  volume = {265},
  pages = {85--99},
  publisher = {PMLR},
  year = {2025},
  url = {https://proceedings.mlr.press/v265/hausner25a.html}
}

@article{hu2025hybrid,
  author = {Hu, Jun and Jin, Pengzhan},
  title = {A Hybrid Iterative Method Based on {MIONet} for {PDEs}: Theory and Numerical Examples},
  journal = {Math. Comp.},
  volume = {95},
  pages = {1327--1359},
  year = {2026},
  doi = {10.1090/mcom/4086}
}

@article{brannick2018optimal,
  title={Optimal interpolation and compatible relaxation in classical algebraic multigrid},
  author={Brannick, James and Cao, Fei and Kahl, Karsten and Falgout, Robert D and Hu, Xiaozhe},
  journal={SIAM Journal on Scientific Computing},
  volume={40},
  number={3},
  pages={A1473--A1493},
  year={2018},
  publisher={SIAM}
}

@article{zou2024,
  author = {Zou, Haifeng and Xu, Xiaowen and Zhang, Chen-Song and Mo, Zeyao},
  title = {AutoAMG($\theta$): An Auto-Tuned AMG Method Based on Deep Learning for Strong Threshold},
  journal = {Communications in Computational Physics},
  year = {2024},
  volume = {36},
  number = {1},
  pages = {200-220},
  doi = {10.4208/cicp.OA-2023-0072},
}
\end{document}